\documentclass[10pt]{amsart}
\numberwithin{equation}{section}
\newcounter{TmpEnumi}
\usepackage{hyperref}
\makeatletter
\renewcommand*{\l@subsection}{%
  \@tocline{2}{0pt}{1pc}{}{%
    \rightskip\@pnumwidth plus\linewidth\relax
    \def\indentlabel##1{\makebox[\@tempdima][l]{##1}}}}
\makeatother
\usepackage{amssymb}
\usepackage{amscd}
\usepackage[all]{xy}
\usepackage[inline]{enumitem}
\usepackage{xcolor}
\usepackage{comment}
\usepackage{cleveref}
\def\today{\number\day\space\ifcase\month\or   January\or February\or
   March\or April\or May\or June\or   July\or August\or September\or
   October\or November\or December\fi\   \number\year}

\theoremstyle{definition}
\newtheorem{thm}{Theorem}[section]
\newtheorem{lem}[thm]{Lemma}
\newtheorem{prp}[thm]{Proposition}
\newtheorem{dfn}[thm]{Definition}

\newtheorem{rmk}[thm]{Remark}

\newtheorem{exa}[thm]{Example}

\newtheorem{qst}[thm]{Question}

\newcommand{\beq}{\begin{equation}}
\newcommand{\eeq}{\end{equation}}
\newcommand{\beqr}{\begin{eqnarray*}}
\newcommand{\eeqr}{\end{eqnarray*}}
\newcommand{\bal}{\begin{align*}}
\newcommand{\eal}{\end{align*}}
\newcommand{\bei}{\begin{itemize}}
\newcommand{\eei}{\end{itemize}}

\newcommand{\ep}{\varepsilon}

\newcommand{\ph}{\varphi}

\newcommand{\N}{{\mathbb{Z}}_{> 0}}

\newcommand{\ZZ}{\mathbb{Z}}
\newcommand{\HH}{\mathcal{H}}
\newcommand{\norm}[1]{\lVert #1 \rVert}

\newcommand{\Lt}{{\mathtt{Lt}}}

\newcommand{\id}{{\operatorname{id}}}

\newcommand{\Aut}{{\operatorname{Aut}}}
\newcommand{\Ad}{{\operatorname{Ad}}}

\newcommand{\I}{\infty}

\title[Rokhlin-type properties and
$\mathcal{Z}$-stability]
{Rokhlin-type properties and
$\mathcal{Z}$-stability}   

\author{Javad Mohammadkarimi}

\address{(Javad Mohammadkarimi) College of Mathematics and Statistics, 
Center of Mathematics, Chongqing University, Chongqing 401331, P.R. China}

\email{javad.mohammadkarimi1369@gmail.com \\ javad@cqu.edu.cn}

\date{22~December 2026}
\thanks{For the purpose of Open Access, the author has applied a 
CC BY public copyright license to any Author Accepted Manuscript 
(AAM) version arising from this submission.}

\begin{document}

\begin{abstract}
We investigate relations between Rokhlin-type properties and 
$\mathcal{Z}$-stability of an underlying C*-algebra $A$ and the related 
crossed product. We prove that by assuming approximate innerness
for an automorphism coming from a compact group action on a unital 
separable C*-algebra $A$, finite Rokhlin dimension with commuting 
towers implies $\mathcal{Z}$-stability of $A$. We prove the analog 
result for the tracial Rokhlin property with comparison and strongly tracially 
approximately innerness. In-between, we give a characterization 
of tracial $\mathcal{Z}$-stability in terms of an embedding of $\mathcal{Z}$ itself
into a quotient. We introduce nearly tracially approximate innerness 
of automorphisms and prove that if some power of an automorphism is 
tracially approximately inner, then we have tracial $\mathcal{Z}$-stability 
of the related crossed product in the presence of the tracial Rokhlin 
property. In all the above results, we do not assume $\mathcal{Z}$-stability 
of the underlying C*-algebra. We introduce local cyclic implementation for 
unital C*-algebras and use that to provide an abstract result that guarantees 
the existence of a nonnuclear tracially $\mathcal{Z}$-stable crossed product. 
Finally, it turns out that for unital separable C*-algebras, local cyclic implementation 
is equivalent to $\mathcal{Z}$-stability.
\end{abstract}

\maketitle

\indent

\tableofcontents

\section{Introduction}
The Jiang-Su algebra, $\mathcal{Z}$, is a simple separable unital infinite dimensional 
C*-algebra with unique tracial state that has the same ordered $K$-theory as complex 
numbers \cite{js}. A simple separable nuclear non-elementary C*-algebras is
$\mathcal{Z}$-stable if and only if it has finite nuclear dimension, by theorem of Castillejos, 
Evington, Tikuisis, White, and Winter in the unital case and by theorem of Castillejos 
and Evington in the nonunital case \cite{cetww,cenonunit}. Without assuming nuclearity, 
R{\o}rdam proved that every simple unital finite $\mathcal{Z}$-stable C*-algebra 
has stable rank one \cite{rordam}.

Hirshberg constructed a simple unital AH-algebra $A$ which fails to be 
$\mathcal{Z}$-stable, although its crossed product by an automorphism 
which has the Rokhlin property is $\mathcal{Z}$-stable. By using duality for the 
circle action and assuming nuclear $\mathcal{Z}$-stability of the underlying 
C*-algebra, there is a non-$\mathcal{Z}$-stable crossed product 
\cite{exotic}. 

In Rokhlin's Lemma, an aperiodic measure-preserving transformation of Borel 
probability space admits a tower of any prescribed finite height whose levels 
almost cover the space \cite{rokhlin, kl}. In C*-algebra setting, the tower 
levels must also approximately commute with the elements of the given finite set. 
Integer actions were studied by Herman and Ocneanu and by Kishimoto on 
UHF algebras \cite{herman,hwz,kish}. Izumi defined the Rokhlin property for finite 
group actions \cite{izumi1,izumi2}. 

For compact group actions on unital C*-algebras, Hirshberg and Winter defined 
the Rokhlin property \cite{gthesis,gstrict,hw}. In the case of compact Lie group acting 
on a compact metrizable space, the geometric requirement is that the action be 
free and its principal bundle is trivial \cite{gstrict}. The restriction of a circle 
action with the Rokhlin property to the subgroup of order $n$ preserves the 
property if the underlying C*-algebra absorbs the UHF algebra of type $n^\infty$ 
\cite{circleuhf}. A circle action with the Rokhlin property can be identified, up to 
conjugacy, as the dual of an approximately representable automorphism 
of its fixed point algebra. On unital Kirchberg algebras, equivariant $KK$-equivalence 
determines conjugacy of such circle actions \cite{gkk}. Replacing 
the sequence of unitaries by a continuous asymptotic path leads to the 
continuous Rokhlin property \cite{gcorr,gcontinuous}.

Hirshberg, Winter, and Zacharias defined Rokhlin dimension for finite group 
and $\mathbb{Z}$-actions \cite{hwz}. Gardella defined finite Rokhlin dimension 
for compact group actions on unital C*-algebras \cite{gdim,hwz}. For actions
of compact Lie groups on compact metrizable spaces, freeness is equivalent to 
finite Rokhlin dimension \cite{gdim,gstrict}. There are some criteria that show
equivariant $K$-theory produces obstructions for an action of a compact Lie 
group to have the $X$-Rokhlin property (and in particular, finite Rokhlin 
dimension with commuting towers in the finite group case). Finite Rokhlin 
dimension with commuting towers of actions of any finite group can be 
arbitrarily large even on simple unital AF-algebras with unique trace 
\cite{hp,hpvalues}.

Being strongly self-absorbing of a unital C*-algebra $D$ under formation of 
crossed product in the setting of compact group action with the Rokhlin property
is permanent. For the case of $\mathbb{Z}$ and $\mathbb{R}$ action, 
$K_1$-injectivity of $D$ is an extra hypothesis for getting the permanence result 
\cite{hw}. In the setting of compact group action with the Rokhlin property, the underlying 
separable C*-algebra $A$ can be nonunital and its $D$-absorption implies 
$D$-absorption of both fixed point algebra and the crossed product. Also, saturation 
makes the fixed point algebra Morita equivalent to the crossed product \cite{gcross}.

Finite Rokhlin dimension with commuting towers also preserves absorption. 
For a separable unital $\mathcal{Z}$-stable C*-algebra, in the case of
$\mathbb{Z}$ and finite group actions, the related crossed product is 
$\mathcal{Z}$-stable \cite{hwz}. Also, this result is true for compact 
group actions under the same tower assumption \cite{greg}.  Gardella and 
Lupini proved that for a compact group acting on separable $D$-absorbing 
C*-algebra $A$, finite Rokhlin dimension with commuting towers implies 
equivariant absorption of the trivial action on $D$ and both fixed point algebra 
and the crossed product absorb $D$ \cite{gl}. Finite Rokhlin dimension with 
commuting towers can also yield bounds on nuclear dimension of C*-algebra 
$A$ \cite{greg,hwz}. Related permanence properties treat residually finite group 
actions, partial actions of finite groups, and fibrewise equivariant absorption over 
finite dimensional bases \cite{sww, agg, fgabs}. Rokhlin dimension and local-triviality 
dimension have also been developed for compact quantum group actions 
\cite{ghtw,gkl}.

Phillips defined the tracial Rokhlin property for finite group actions on unital simple 
C*-algebras \cite{phillips}. Blackadar constructed a symmetry of the CAR 
algebra whose crossed product is not AF \cite{blackadar}. However, the symmetry 
has the tracial Rokhlin property \cite{phillipsex}. Osaka and Phillips defined the tracial 
Rokhlin property for integer actions on simple unital C*-algebras. Lin and Osaka's
definition asks for cyclic condition that requires a return from its last level to its first 
\cite{linos,osph}. Sato defined a kind of the Rokhlin property for automorphisms 
of projectionless C*-algebras \cite{sato}. For finite groups, Hirshberg and Orovitz 
used positive contractions in place of projections and defined generalized tracial 
Rokhlin property for finite group actions on simple unital C*-algebras \cite{ho}. 
Forough and Golestani defined the weak tracial Rokhlin property for finite group 
actions on simple nonunital C*-algebras \cite{fg}. In the case of a finite group action 
on a simple unital infinite dimensional finite C*-algebra with strict comparison by 
quasitraces and at most countably many extreme quasitraces, finite Rokhlin dimension 
with commuting towers implies weak tracial Rokhlin property \cite{ghs}. Amini and 
the author gave a survey for these notions and their von Neumann 
algebra counterparts \cite{amsurv}.

Phillips and the author defined the restricted tracial Rokhlin property 
with comparison for compact group actions on simple unital C*-algebras 
\cite{mp1}. They constructed a circle action on a simple unital AT-algebra and 
Kirchberg algebra that has the tracial Rokhlin property with comparison and has 
infinite Rokhlin dimension with commuting towers \cite{mp2}.
Compact group action on simple separable unital infinite dimensional  nuclear 
C*-algebra with the restricted tracial Rokhlin property with comparison implies 
that the crossed product preserves $\mathcal{Z}$-stability. 
For simple unital pure stably finite C*-algebra $A$, Archey, Buck, Phillips, Seth,
and the author obtained pureness of the crossed product for the tracial Rokhlin 
property with comparison. They also proved permanence of pureness when the action
has finite Rokhlin dimension with commuting towers \cite{abmps}.

Strong outerness of discrete group actions provides another route for permanence 
properties. On a simple unital C*-algebra with nonempty tracial state space, 
strong outerness requires each nontrivial group element to induce an outer 
automorphism of the tracial von Neumann algebra for every tracial state it fixes 
\cite{ms}. Matui and Sato obtained $\mathcal{Z}$-stable crossed products for 
strongly outer actions \cite{ms}. Building on \cite{ghearly}, Gardella, Hirshberg, 
and Vaccaro considered a countable discrete amenable group acting on a simple 
separable unital nuclear C*-algebra with nonempty trace space. If the trace orbits 
are finite with uniformly bounded cardinalities, then strong outerness of the action 
$\alpha$ is equivalent to the weak tracial Rokhlin property of $\alpha \otimes
\mathrm{id}_{\mathcal{Z}}$. For residually finite group case, it is also equivalent to 
Rokhlin dimension at most two for the tensor product action, allowing noncommuting 
towers \cite{ghv}.

For simple separable unital nuclear $\mathcal{Z}$-stable C*-algebra $A$, 
Gardella, Geffen, Naryshkin, and Vaccaro used a McDuff-type condition relative 
to invariant traces to obtain $\mathcal{Z}$-stability of crossed product in 
the stably finite case for outer actions of countable discrete amenable 
groups \cite{ggnv}. Szab\'o and Wouters characterized equivariant 
$\mathcal{Z}$-stability for actions of these groups by equivariant uniform 
property $\Gamma$ \cite{szw}. OpenAI's October 2026 preprint proved 
equivariant $\mathcal{Z}$-stability for every action of a countable discrete 
amenable group on such an $A$ in the stably finite case \cite{op26}. Every 
amenable action of a countable discrete group on a simple separable unital 
nuclear $\mathcal{Z}$-stable C*-algebra is equivariant $\mathcal{Z}$-stable. 
Also, the reduced crossed product is $\mathcal{Z}$-stable, when an action of 
countable discrete group on simple separable unital nuclear $\mathcal{Z}$-stable 
C*-algebra is amenable \cite{g2026}.

Elliott and Niu proved that for a minimal homeomorphism of an infinite compact 
metrizable space, if the mean dimension is zero, then the related crossed product is 
$\mathcal{Z}$-stable \cite{en}. For an infinite finitely generated group of polynomial 
growth acting on a compact metrizable space with the small boundary property, 
Gardella, Geffen, Gesing, Kopsacheilis, and Naryshkin showed that the crossed product
is classifiable exactly when the action is minimal and topologically free \cite{ggen}. 
The author of \cite{gsurvey} explained the role of such criteria in classification.

A separable C*-algebra $A$ equipped with a residually finite group action that has
finite Rokhlin dimension with commuting towers is $\mathcal{Z}$-stable 
if one nontrivial element of the group acts by an approximately inner automorphism 
\cite{hirsh}. For finite abelian groups acting on separable unital C*-algebras, 
Izumi's duality exchanges approximate representability with the Rokhlin property 
\cite{izumi1}. For second countable compact abelian groups, Rokhlin dimension 
of the action was identified with the representability dimension of its dual \cite{ghs}. 

An automorphism of a simple separable unital infinite dimensional C*-algebra 
is tracially approximately inner when it induces the identity on $K_0$ modulo 
infinitesimals \cite{phillips}. There is a tracially approximately representable 
symmetry of a simple AF-algebra whose nontrivial action on $K_0$ rules out 
norm approximate innerness \cite{phillipsex}. A strongly tracially approximately 
inner automorphism coming from generator of a finite cyclic group action on simple 
separable unital infinite dimensional C*-algebras with the tracial Rokhlin property 
implies tracial approximate representability \cite{phillips}. For a finite abelian action 
on such an algebra with simple crossed product, the tracial Rokhlin property can 
be identified with tracial approximate representability of the dual \cite{phillips}. 
Asadi-Vasfi proved the weak tracial counterpart for pointwise outer actions 
\cite{asadiweak}.

In a case of a finite group action on simple separable unital infinite dimensional 
C*-algebra $A$ with the generalized tracial Rokhlin property, stable rank one 
implies tracial $\mathcal{Z}$-stability of $A$, when some nontrivial element 
of the group acts by a strongly tracially approximately inner automorphism. 
If $A$ is also nuclear, it is $\mathcal{Z}$-stable \cite{hirsh,ho}.

Nearly approximate innerness provides approximate implementers for selected 
large powers along orbit segments and by combining with the Rokhlin property on a 
separable unital C*-algebra, it implies $\mathcal{Z}$-stability of the crossed 
product \cite{hirsh}. 

The paper is organized as follows. In section \ref{RokZst}, we prove that for a compact 
group action on a unital C*-algebra with finite Rokhlin dimension with commuting towers, 
approximate innerness of automorphism coming from a nontrivial element of the acting 
group implies $\mathcal{Z}$-stability of the underlying C*-algebra. This is a generalization 
of Theorem 1.1 of \cite{hirsh}.

In section \ref{TRPTZst}, we prove that for a compact group action on a simple separable 
unital infinite dimensional stably finite C*-algebra with the tracial Rokhlin property with 
comparison, strongly tracially approximate innerness of an automorphism coming from 
a nontrivial element of the acting group implies tracial $\mathcal{Z}$-stability of $A$. We prove
it by giving a new characterization of tracial $\mathcal{Z}$-stability via embedding of 
$\mathcal{Z}$ into a ``more quotient" of cenral sequence algebras. This is a generalization 
of Theorem 2.1 of \cite{hirsh} without assuming stable rank one.

In section \ref{NTRAppInn}, we define nearly tracially approximately inner automorphisms. 
We prove that, if some power of an automorphism is tracially approximately inner, then we 
have tracial $\mathcal{Z}$-stability of the related crossed product in the presence of the 
tracial Rokhlin property.

In section \ref{LCIZsta}, we define local cyclic implementation for unital C*-algebras for the 
purpose of finding non-$\mathcal{Z}$-stable crossed products. By using local cyclic 
implementation and under some mild conditions, we prove the existence of a non-nuclear 
non-$\mathcal{Z}$-stable tracially $\mathcal{Z}$-stable crossed product. Finally, we prove 
that a unital separable C*-algebra is $\mathcal{Z}$-stable if and only if it has local 
cyclic implementation.

In the rest of this section, we collect some notation and references that we need for this 
paper.

The C*-algebra of $n \times n$ matrices will be denoted by $M_n$. If $C$ is a 
C*-algebra, we write $C_+$ for the set of positive elements in $C$ . If $C$ is unital, 
we denote its tracial state space by $\mathrm{T} (C)$, its set of normalized
$2$-quasitraces by $\mathrm{QT} (C)$. The set of unitary operators on a Hilbert 
space $\mathcal{H}$ is denoted by $U (\mathcal{H})$. We denote the circle 
group by $\mathbb{T}$, and identify it with $\{ \zeta \in \mathbb{C} \colon |\zeta| = 1\}$.

An action $\alpha \colon G \to  \mathrm{Aut}(A)$ of a group $G$ on a C*-algebra 
$A$ is assumed continuous unless stated otherwise. Also, we denote by $A^\alpha$
the fixed point subalgebra of $A$ under $\alpha$. If G is a locally compact group, 
we denote by $\texttt{Lt} \colon G \to \mathrm{Aut} (C_0 (G))$ the action of $G$ 
on $C_0 (G)$ induced by the action of $G$ on itself by left translation.
For completely positive contractive, as usual we write cpc.

For the Cuntz semigroup, we refer the reader to \cite{csemi} and to more recent papers, 
for example \cite{htsemi} and \cite{gpsemi}.

\flushbottom
\section{Rokhlin dimension and 
\texorpdfstring{$\mathcal{Z}$}{Z}-stability} \label{RokZst}
In this section, we generalize Theorem 1.1 of \cite{hirsh} to 
compact groups. Our proof used the same general strategy as
the proof of that theorem.

We begin by introducing some notations and terminology.

\begin{dfn}\label{df:SeqAlgs}
Let $A$ be a C*-algebra. Let $\ell^{\infty} (\mathbb{N}, A)$ denote the set of all 
bounded sequences in $A$ with the supremum norm and pointwise operations. Set
\[
c_{0} (\mathbb{N}, A)=\{(a_{n})_{n \in \mathbb{N}} 
\in \ell^{\infty} (\mathbb{N}, A) \colon 
\lim_{n \to \infty}\|a_{n}\| = 0\}.
\]
Then $c_{0} (\mathbb{N}, A)$ is an ideal in $\ell^\infty (\mathbb{N}, A)$, and
 we denote the quotient
$\ell^{\infty} (\mathbb{N}, A) / c_{0} (\mathbb{N}, A)$ by $A_{\infty}$.
We write $q \colon \ell^{\infty} (\mathbb{N}, A) \to A_{\infty}$ for the 
quotient map. We identify $A$ with the subalgebra of
$\ell^{\infty} (\mathbb{N}, A)$ consisting of the constant sequences, 
and with a subalgebra of $A_{\infty}$ by taking its image under $q$. 
We set
\[\ell^\I_\alpha(\mathbb{N},A)=\{a \in \ell^\I (\mathbb{N},A)\colon g \mapsto 
\alpha^\I_g (a) \mbox{ is continuous}\}.\]
We also set $A_{\I,\alpha} = q(\ell^\I_\alpha(\mathbb{N},A))$. 
By construction, $A_{\I,\alpha}$ is invariant under $\alpha_\I$.
In the following, sometimes we write $F (A) = A_\infty \cap A'$ 
and $F_\alpha (A) = A_{\I,\alpha} \cap A'$.
\end{dfn}

\begin{dfn} [Definition 3.2 of \cite{gdim}]\label{def finite Rdim}
Let $G$ be a second countable Hausdorff compact group, let $A$ be 
a unital C*-algebra and let $\alpha \colon G \to \Aut(A)$ be an action. 
We say that $\alpha$ has Rokhlin dimension $d$, if $d$ is the least integer 
such that there exist equivariant completely positive contractive order zero
maps
\[
\varphi_0,\ldots,\varphi_d\colon (C(G),\texttt{Lt}) 
\to (A_{\I,\alpha}\cap A',\alpha_\I)
\]
such that $\varphi_0(1)+\ldots+\varphi_d(1)=1$.

We denote the  Rokhlin dimension of $\alpha$ by  $\mathrm{dim}_{\mathrm{Rok}} 
(\alpha)$. If no integer $d$ as above exists, we say that $\alpha$ has 
\emph{infinite Rokhlin dimension}, and denote it by $\mathrm{dim}_{\mathrm{Rok}} 
(\alpha) = \infty$. If one can always choose the maps $\varphi_0,\ldots,\varphi_d$ 
to have commuting ranges, then we say that $\alpha$ has \emph{Rokhlin dimension $d$ with 
commuting towers}, and write $\mathrm{dim}^{c}_{\mathrm{Rok}} (\alpha)=d$.
\end{dfn}

\begin{lem}\label{lem:group}
Let $G$ be a second countable compact Hausdorff group, let $A$ be a
C*-algebra, and let $\alpha \colon G \to \mathrm{Aut}(A)$ be an action.
Suppose $g_{0} \in G$ is a nontrivial element such that $\alpha_{g_{0}}$ 
is approximately inner. Then there exist a compact Lie group $K$, 
a continuous surjective homomorphism $q \colon G \to K$, and an 
element $h \in G$ such that $\alpha_{h}$ is approximately inner 
and $q (h)$ has finite order $n \geq 2$.
\end{lem}

\begin{proof}
Let $H = \overline{\langle g_{0}\rangle}$. It is a nontrivial compact abelian
subgroup of $G$. Every integer power of $\alpha_{g_{0}}$ is approximately
inner. Hence $\alpha_{h}$ is approximately inner for every $h \in H$.

By Peter-Weyl theorem, there is a finite dimensional irreducible representation 
$\pi \colon G \to U (\mathcal{H})$ with $\pi (g_{0}) \neq 1$, see \cite{PW}. 
Set $K = \pi (G)$ and let $q \colon G \to K$ be the resulting surjection. 
The group $K$ is compact and therefore closed in $U (\mathcal{H})$, 
by the closed subgroup theorem it is a compact Lie group. Similarly, 
$L = q (H)$ is a nontrivial compact abelian Lie group.

Suppose $L$ is finite, then choose any nontrivial element $s \in L$. 
Suppose $L$ is infinite. Since $L$ is a Lie group, its identity component 
$L^\circ$ is an open and closed subgroup of $L$, by explanation before 
Theorem 0.15 of \cite{knap}. In particular, $L^\circ$ is a compact connected 
abelian Lie group. Moreover, $\mathrm{dim} (L^\circ) = \mathrm{dim} (L) >0$,
since otherwise $L$ would be discrete and hence finite by compactness.
By Corollary 1.103(c) of \cite{knap}, there exists an integer $n \geq 1$ such 
that $L^\circ \cong \mathbb{T}^n$. In particular, $L^\circ$ contains 
a nontrivial element $s$ of finite order.

In either case $n = \mathrm{ord} (s) \geq 2$ is finite. Choose $h \in H$ with 
$q (h) = s$.
\end{proof}

The following three standard and basic lemmas should be known, we bring 
them here just for completeness. They implicitly come from the proof
of Theorem 1.1 of \cite{hirsh}. We did not find any reference proving these
lemmas, so we prove them.

Let $q \colon G \to K$ be a continuous surjective homomorphism 
of compact groups and consider $q^* \colon C (K) \to C (G)$ 
given by $q^* (f) = f \circ q$.

\begin{lem}\label{lem:pullback}
Let $G$ and $K$ be compact groups. Let $q \colon G \to K$ be a continuous 
surjective homomorphism. Let $B$ be a unital C*-algebra with an action 
$\gamma \colon G \to \mathrm{Aut} (B)$. Suppose that $\varphi_{0}, \ldots, 
\varphi_{d} \colon C (G) \to B$ are equivariant cpc order zero maps 
with commuting ranges and $\sum_{j = 0} ^d \varphi_{j} (1) = 1_{B}$. 
Let $\psi_{j} = \varphi_{j} \circ q^{*} \colon C (K) \to B$. 
Then $\psi_j$s are cpc order zero maps with commuting ranges,
$\sum_{j = 0} ^d \psi_j (1) = 1_B$, and 
\begin{equation}\label{eq:psi-equiv}
\gamma_g (\psi_j (f)) = \psi_j (\Lt_{q (g)} f),
\end{equation}
for all $g \in G$ and $f \in C (K)$.
\end{lem}

\begin{proof}
The map $q^{*}$ is a unital injective $*$-homomorphism. Complete positivity
and contractivity are preserved under composition. If $f_{1}, f_{2} \geq 0$
and $f_{1} f_{2} = 0$, then $q^* (f_1) q^* (f_2) = 0$, so order zero of
$\varphi_j$ implies $\psi_j (f_1) \psi_j (f_2) = 0$. Commuting ranges and the
sum condition follow immediately from the corresponding properties
of the $\varphi_j$. Finally,
\[
 \Lt_g(q^*f)(x)=f(q(g)^{-1}q(x))
 =q^*(\Lt_{q(g)}f)(x),
\]
which proves \eqref{eq:psi-equiv} by equivariance of $\varphi_j$.
\end{proof}

\begin{lem}\label{lem:reindex}
Let $A$ be a unital C*-algebra and let $r \colon \mathbb{N} \to \mathbb{N}$ 
be a strictly increasing map. Define
$R \colon A_\infty \to A_\infty$,
by  $R ([(a_{n})_{n}]) = [(a_{r (m)})_{m}]$.
Th following holds for the map $R$:
\begin{enumerate}
\item \label{W_defi_Con_Unit}
It is well-defined unital $*$-homomorphism and fixes the constant copy of $A$ pointwise.
\item \label{restriction}
It maps $F (A)$ into $F (A)$. Hence its restriction
$R_F : F(A)\to F(A)$ is a unital $*$-homomorphism.
\item \label{equirestrict}
Let $\alpha \colon G \to \Aut(A)$ be a continuous action of a topological group $G$ 
on $A$. Let $g \in G$, we have $R \alpha_{\infty, g} = \alpha_{\infty, g} R$.
Moreover, $R (A_{\infty, \alpha}) \subseteq A_{\infty, \alpha}$ 
and $R_{F} (F_{\alpha} (A)) \subseteq F_{\alpha} (A)$.
The restriction of $R_F$ to $F_\alpha(A)$ is unital and equivariant.
\item \label{compos_R}
If $D$ is a unital C*-algebra with an action $\delta \colon G \to \mathrm{Aut} (D)$
and $\Phi_0:D\to F_\alpha(A)$ is a unital equivariant
$*$-homomorphism, then
\[
\Phi = R \circ \Phi_{0} \colon D \to F_{\alpha} (A)
\]
is again a unital equivariant $*$-homomorphism.
\end{enumerate}
\end{lem}

\begin{proof}
Because $r$ is strictly increasing, $r(m) \geq m$ for every $m$, and
in particular $r (m) \to \infty$. Define
$\widetilde{R} \colon \ell^{\infty} (\mathbb{N}, A) \to 
\ell^{\infty} (\mathbb{N}, A)$, by $\widetilde{R} ((a_{n})) = (a_{r(m)})_{m}$,
which is bounded, since
\[
\|\widetilde{R} ((a_{n}))\|_{\infty}
=\sup_{m}\|a_{r (m)}\|
\leq \sup_{n}\|a_{n}\|.
\]
If $(a_{n})_n \in c_{0} (\mathbb{N}, A)$, then for every $\varepsilon>0$ there is $N$
such that $\|a_{n}\|<\varepsilon$ for all $n \geq N$. For $m \geq N$,
we have $r (m) \geq m \geq N$, so $\|a_{r (m)}\|<\varepsilon$.
This proves
\[
 \widetilde{R} (c_{0} (\mathbb{N}, A)) \subseteq c_{0} (\mathbb{N}, A).
\]

Suppose now that $[(a_{n})] = [(b_{n})]$. Then $(a_{n} - b_{n}) \in c_{0} 
(\mathbb{N}, A)$ and the preceding argument implies
$(a_{r (m)} - b_{r (m)})_{m} \in c_{0} (\mathbb{N}, A)$. Therefore
\[
 [(a_{r (m)})_{m}] = [(b_{r (m)})_{m}].
\]
This proves that the map $R$ is independent of the representative.
Equivalently,
\begin{equation}\label{eq:quotient-diagram}
 R q_{A} = q_{A} \widetilde{R}.
\end{equation}

For $a = (a_{n}), b = (b_{n}) \in \ell^{\infty} (\mathbb{N}, A)$, and 
$\lambda,\mu \in \mathbb{C}$, the coordinatewise formulas yield
\begin{enumerate} 
\item 
$\widetilde{R} (\lambda a + \mu b)
= \lambda \widetilde{R} (a) + \mu \widetilde{R} (b)$.
\item
$\widetilde{R} (ab) = \widetilde{R} (a) \widetilde{R} (b)$.
\item
$\widetilde{R} (a^{*}) = \widetilde{R} (a)^{*}$.
\end{enumerate}
By using \eqref{eq:quotient-diagram} and the three above identities, we can see that 
$R$ is a $*$-homomorphism.

For any $a\in A$, the constant sequence $(a, a, \ldots)$ is unchanged
under $\widetilde{R}$. Thus $R (a) = a$ for the embedded copy of $A$.
Taking $a = 1_{A}$ proves unitality. This is \eqref{W_defi_Con_Unit}.

Let $x \in F (A)$ and $a \in A$. Since $R$ fixes $a$ and is
multiplicative, we have
\[
[R (x), a]
=R (x) R (a) - R (a) R (x)
= R (x a - a x) = 0.
\]
Thus $R(x) \in F(A)$. Therefore, $R_{F}$ is a unital $*$-homomorphism 
$F (A) \to  F(A)$. This is \eqref{restriction}.

For $a = (a_{n}) \in \ell^{\infty} (\mathbb{N}, A)$, $g \in G$, and $m \in \mathbb{N}$,
\[
\bigl(\widetilde{R} \widetilde{\alpha}_{g} (a) \bigr)_{m}
= \alpha_{g} (a_{r (m)})
= \bigl(\widetilde{\alpha}_{g} \widetilde{R} (a)\bigr)_{m}.
\]
By passing to the quotient, for $g \in G$, we have
\begin{equation}\label{eq:equiv}
R \alpha_{\infty, g}=\alpha_{\infty, g} R.
\end{equation}
Also, for $x \in F (A)$ and $a \in A$, we have 
\[
[\alpha_{\infty, g} (x), a]
=\alpha_{\infty, g}\bigl([x, \alpha_{g^{-1}} (a)]\bigr) = 0.
\]

Let $a = (a_{n}) \in \ell^{\infty}_{\alpha} (\mathbb{N}, A)$, and fix $g_{0} \in G$.
We have
\begin{align*}
&\|\widetilde{\alpha}_{g} (\widetilde{R} (a))
-\widetilde{\alpha}_{g_{0}}(\widetilde{R} (a))\|_{\infty}\\
&\qquad=\sup_{m}\|\alpha_{g}(a_{r (m)})
-\alpha_{g_{0}}(a_{r (m)})\|\\
&\qquad\leq \sup_{n} \|\alpha_{g} (a_{n}) - \alpha_{g_{0}}(a_{n})\|\\
&\qquad=\|\widetilde{\alpha}_{g} (a)-\widetilde{\alpha}_{g_{0}} (a)\|_{\infty}
\to 0,
\end{align*}
as $g \to g_{0}$. Thus $\widetilde{R} (a) \in \ell^{\infty}_{\alpha} (\mathbb{N},A)$.
If $x\in A_{\infty, \alpha}$, choose such a representative $a$ with
$x = q_{A} (a)$. By using \eqref{eq:quotient-diagram}, we have
\[
R (x) = q_{A} (\widetilde{R} (a)) \in A_{\infty, \alpha}.
\]
This yields
\[
 R (F_{\alpha} (A))
= R (A_{\infty, \alpha} \cap A')
 \subseteq A_{\infty, \alpha} \cap A'
= F_{\alpha} (A).
\]

Finally, we obtain that the restriction of $R$ to $F_{\alpha} (A)$ is unital and 
equivariant. This is \eqref{equirestrict}.

Let $\Phi_{0}$ be as in \eqref{compos_R} and set $\Phi = R \Phi_{0}$, which 
is a homomorphism where its range lies in $F_{\alpha} (A)$. Also, we have 
\[
\Phi (1_{D}) = R (\Phi_{0} (1_{D})) = R (1_{A_{\infty}}) = 1_{A_{\infty}}.
\]
For every $g \in G$ and $f \in D$,
\[
\alpha_{\infty, g}(\Phi (f))
= \alpha_{\infty, g} (R \Phi_{0} (f))
= R \alpha_{\infty, g}(\Phi_{0} (f))
= R \Phi_{0} (\delta_{g} (f))
= \Phi (\delta_{g} (f)).
\]
This is \eqref{compos_R} and completes the proof.
\end{proof}

The following lemma adapts the reindexing argument of Lemma~1.4(1) of \cite{hirsh}.

\begin{lem}
\label{lem:reindex-unital}
Let $A$ be unital, let $D$ be a separable C*-algebra, and let
$\Lambda_{0} \colon D \to A_{\infty} \cap A'$ be a bounded linear map. For every
separable subset $S\subseteq A_{\infty}$, there is a reindexing $R$ as
in Lemma~\ref{lem:reindex} such that
\[
[R \Lambda_{0} (D), S]=0.
\]
If $\Lambda_{0}$ is a unital equivariant $*$-homomorphism into
$A_{\infty, \alpha} \cap A'$, then $R \Lambda_{0}$ has all these
properties.
\end{lem}

\begin{proof}
Choose dense sequences $(f_{j})_{j}$ in the unit ball of $D$ and $(s_{i})_{i}$ in
$S$. Choose bounded representatives
\[
\Lambda_{0} (f_{j}) = [(x_{j, k})_{k}], \qquad s_{i} = [(s_{i,m})_{m}].
\]
For each fixed $m$, all $s_{i ,m}$ with $i \leq m$ are fixed elements of
$A$. Centrality of the sequences $(x_{j, k})_{k}$ allows us to choose
$r (m)> r(m - 1)$, with $r(m) \geq m$, such that
\[
\|[x_{j, r (m)}, s_{i, m}]\| < \frac{1}{m} \qquad (i, j \leq m).
\]
In the sequence quotient these commutators are zero. Density and
boundedness imply the statement for all of $D$ and $S$. The last
statement follows from Lemma \ref{lem:reindex}.
\end{proof}

The following lemma is a detailed explicit and expanded version of the construction 
in Lemma 4.3 of \cite{gdim} and its proof. We include the complete argument here.

Let $K$ be a compact metrizable space and let
$d \in\{0, 1, 2, \ldots\}$. Set
\[
\Delta_{d} = \left\{(t_{0}, \ldots, t_{d}) \in [0, 1]^{d + 1} \colon
\sum_{j = 0}^{d} t_{j} = 1 \right\}.
\]
Define the join of $d + 1$ copies of $K$ by
\begin{equation}\label{eq:join-quotient}
 X = K^{*(d + 1)} = (\Delta_{d} \times K^{d+1})/{\sim},
\end{equation}
where $(t, k) \sim(s, l)$ precisely when $t = s$ and $k_{j} = l_{j}$ for 
every $j$ with $t_{j}>0$. Write a point as $[t_{0},k_{0}; \ldots; t_{d}, k_{d}]$. 
When $t_{j} = 0$, we do not consider the entry $k_{j}$.

Suppose that $f \in C(K)$. We would like to construct a continuous function on the cone
\[
C K = \frac{[0,1] \times K}{\{0\} \times K},
\]
satisfying
\[
u_f ([0, k]) = 0
\]
and
\[
u_f ([1, k]) = f (k).
\]
The simplest choice is linear interpolation between these two values:
\[
u_f ([t, k]) = t f (k).
\]
Now, recall the canonical identification
\[
C_0 ((0, 1]) \otimes C (K)
\cong C_0 ((0, 1] \times K).
\]

Under this identification, $\mathrm{id}_{(0,1]} \otimes f$
corresponds precisely to the function $(t, k) \mapsto t f (k)$.
Consequently, $u_f = \mathrm{id}_{(0,1]} \otimes f$.

This is exactly the canonical construction appearing in
Corollary 4.1 of \cite{WZ}.

In particular, their result explains why the map $C (K) \to C(CK)$ given by  
$f \mapsto u_f$ is a cpc order zero map. Now, consider \eqref{eq:cone-model}. 
For each $j = 0, \ldots, d$, there is a natural continuous coordinate projection 
$p_j \colon X \to C K$ given by $p_j ([t, k]) = [t_j, k_j]$.
This induces a unital $*$-homomorphism $p_j^* \colon C (C K) \to C (X)$
defined by $p_j^* (F) = F \circ p_j$.
Now, we already have the canonical order zero map
$\eta \colon C (K) \to C (C K)$, given by $\eta (f) = u_f$.

It is therefore natural to consider the composition
\[
C(K) \xrightarrow{\;\eta\;} C(CK) \xrightarrow{\;p_j^*\;}
C(X).
\]

Define $\iota_j = p_j^* \circ \eta$. Then
\[
\begin{aligned}
\iota_j (f) ([t, k])
& = (p_j^* \circ \eta)(f)([t, k])\\
& = u_f (p_j ([t, k]))\\
& = u_f ([t_j, k_j])\\
& = t_j f (k_j).
\end{aligned}
\]

Hence, $\iota_j (f) ([t, k]) = t_j f (k_j)$.

\begin{lem} \label{join}
Let $K$ be a compact metrizable space and set $X = K^{*(d + 1)}$.
Then the following statements hold.
\begin{enumerate}
\item \label{displayX}
$X$ is a compact metrizable space. 
 Also, let $r$ be the height function on the cone $CK$, that is, 
$ r \colon CK \to [0,1]$ with $r ([t, k]) = t$.
We have
\begin{equation}\label{eq:cone-model}
X \cong\left\{(z_{0}, \ldots, z_{d}) \in (CK)^{d + 1} \colon
\sum_{j = 0}^{d} r (z_{j}) = 1\right\}.
\end{equation}

\item \label{generating}
For $0 \leq j \leq d$, the map
\begin{equation}\label{eq:iota}
\iota_{j} \colon C (K) \to C(X)
\end{equation}
given by $\iota_{j} (f) ([t, k]) = t_{j} f (k_{j})$
defines a cpc order zero map (see explanation before the lemma).
The ranges commute, and we have 
\begin{equation}\label{eq:iota-relations}
\sum_{j = 0}^{d} \iota_{j} (1) = 1_{C (X)} \quad \mbox{and} \quad
 C^{*}\left(\bigcup_{j = 0}^{d} \iota_{j} (C (K))\right) = C (X).
\end{equation}

\item \label{uniquedmaps}
Let $B$ be a unital C*-algebra and let
$\psi_{0}, \ldots, \psi_{d} \colon C (K) \to B$ be cpc order zero maps
satisfying 
\begin{equation}\label{eq:psi-relations}
[\psi_{i} (f), \psi_{j} (g)] = 0 \quad \mbox{and}
\quad \sum_{j = 0}^{d} \psi_{j} (1) = 1_{B},
\end{equation}
for $i \neq j \in \{1, \ldots, d\}$ and $f, g \in C (K)$.
Then, there is a unital $*$-homomorphism
\begin{equation}\label{eq:Phi-property}
 \Phi_{0} \colon C (X) \to B,
\end{equation}
such that $\Phi_{0} \circ \iota_{j} = \psi_{j}$, for $j = 0, \ldots, d$.
\item \label{ijequivariant}
Suppose, in addition, that $K$ is a topological group. Its diagonal left action on $X$,
\begin{equation}\label{eq:action}
g \cdot [t_{0}, k_{0}; \ldots ; t_{d}, k_{d}]
= [t_{0}, g k_{0} ; \ldots ; t_{d}, g k_{d}],
\end{equation}
is continuous and free. By considering left translation action of $K$ on $C (K)$
 and induced left translation action of $K$ on $C (X)$, the maps $\iota_{j}$ 
are equivariant. 
\end{enumerate}
\end{lem}

\begin{proof}
The cone and finite join quotient constructions are described in
\cite{hat}, see also \cite{mil} for the weighted coordinate
description. The fact that the cone of a compact metrizable space is
compact metrizable is stated in \cite{anto}.

The map that sends $[t,k]$ to
$([t_0,k_0],\ldots,[t_d,k_d])$ is a continuous bijection from
the compact quotient in \eqref{eq:join-quotient} onto the Hausdorff
subspace in \eqref{eq:cone-model}, hence that is a homeomorphism.
That subspace is closed in the compact metrizable space $(CK)^{d+1}$,
since the sum of the continuous heights equals $1$ there.
It is nonempty by taking heights $(1,0,\ldots,0)$ and any point of $K$.
This is \eqref{displayX}.

For $f\in C (K)$, the function $(t, k)\mapsto t f(k)$ is continuous and
constant on the equivalence classes defining $CK$. It therefore
descends to a continuous function $ u_f \colon CK \to \mathbb{C}$, 
defined by $u_{f} ([t, k]) = t f (k)$. Also, $\iota_{j} (f)$ is $u_{f}$ 
composed with the $j$th coordinate projection. Thus \eqref{eq:iota} 
is well defined and continuous. Linearity and
$\iota_{j} (\overline{f}) = \iota_{j} (f)^{*}$ follow pointwise. Also
$\|\iota_{j} (f)\| \leq \|f\|$.
For complete positivity, let $n \geq 1$ and
$[f_{a b}]_{a, b = 1}^{n} \in M_{n} (C (K))_+$. At a point 
$x = [t, k]$ with $t_{j} >0$ the matrix of images is
\[
[\iota_{j}(f_{a b}) (x)]_{a, b = 1}^{n}
= t_{j} [f_{a b}(k_{j})]_{a, b = 1}^{n} \geq 0,
\]
and at $t_{j} = 0$ it is the zero matrix. Positivity in $M_{n} (C(X))$ is pointwise
positivity, so every matrix amplification is positive. Hence $\iota_{j}$
is cpc. If $f, g \geq 0$ and $f g = 0$, then
\[
\iota_{j} (f) (x) \iota_{j} (g) (x) = t_{j}^{2} f (k_{j}) g (k_{j}) = 0.
\]
This proves order zero.

Commutativity of $C(X)$ yields commuting ranges, while
$\iota_{j} (1) (x) = t_{j}$ yields the sum identity in
\eqref{eq:iota-relations}.

By using Corollary 4.1 of \cite{WZ}, we can associate an
order zero map from $C(K)$ with a homomorphism from
$C_{0} ((0,1]) \otimes C (K)$. In our case this homomorphism is
\begin{equation}\label{eq:cone-homomorphism}
 a\otimes f \longmapsto
 \bigl ([t, k] \longmapsto a (t_{j}) f (k_{j}) \bigr),
\end{equation}
where $a (0) = 0$(see also the explanation before the lemma). The 
preceding pointwise argument explicitly verifies complete positivity and 
order zero for these canonical maps.

Let $\mathcal{A}$ be the $*$-algebra generated by $\iota_{j} (f)$ for $j = 0, \ldots, d$.
It contains $1_{C (X)}$ because $\sum_{j} \iota_{j} (1) = 1$.
If $x = [t, k]$ and $x' = [s, l]$ are distinct, then either $t_{j} \neq s_{j}$
for some $j$, in which case $\iota_{j} (1)$ separates them, or $t = s$
and there is a $j$ with $t_{j} > 0$ and $k_{j} \neq l_{j}$. In the latter case
choose $f \in C (K)$ with $f (k_{j}) \neq f(l_{j})$. Then $\iota_{j} (f)$ separates 
$x$ and $x'$. Thus $\mathcal{A}$ separates points. By, Stone-Weierstrass theorem
we have $\overline{\mathcal{A}} = C (X)$. This is \eqref{generating}.

Now, set $h_j=\psi_j(1)$ and $C_{j} = C^{*}(\psi_{j} (C (K)))$. By using Theorem 3.3 
of \cite{WZ}, we get a $*$-homomorphism $\pi_j \colon C (K) \to 
M (C_{j})$ such that
\[
\psi_{j} (f) = h_{j} \pi_{j} (f) = \pi_{j} (f) h_{j}.
\]
For $f, g \in C (K)$, we have
\begin{align}
\psi_{j} (f) \psi_{j} (g)
& = h_{j}^{2} \pi_{j} (f) \pi_{j} (g)
= h_{j}^{2} \pi_{j} (f g)
= h_{j} \psi_{j} (f g).\label{eq:order-zero-identity}
\end{align}
If $\psi_{j} = 0$, the same identity holds trivially.

Since $fg=gf$, identity~\eqref{eq:order-zero-identity} shows that the
range of each individual $\psi_{j}$ commutes with itself. Its range
is closed under adjoints because $\psi_{j}$ is positive and hence
$*$-preserving. Together with the pairwise assumption in
\eqref{eq:psi-relations}, this proves that $B_{0} = C^*(\bigcup_j \psi_j (C (K)))$ 
is commutative. Moreover, $1_{B}=\sum_{j} h_{j} \in B_{0}$. Thus $B_{0}$ 
is a nonzero unital commutative $C^*$-algebra with the same unit as $B$.

Let $\chi \colon B_{0} \to \mathbb{C}$ be a character. It satisfies $\chi(1_{B}) 
= 1$ and is positive. Set $t_{j} = \chi(h_{j})$ and $\lambda_{j} (f) = \chi (\psi_{j} (f))$.
Since $h_{j}$ is a positive contraction and $\sum_{j} h_{j} = 1_{B}$, we have
\begin{equation}\label{eq:weights}
 0 \leq t_{j} \leq 1,\qquad \sum_{j = 0}^{d} t_{j} = 1.
\end{equation}
The functional $\lambda_{j}$ is positive and
$\lambda_{j} (1) = t_{j}$.

If $t_{j} = 0$, then for every real valued $f \in C (K)$,
$ - \|f\| 1 \leq f \leq \|f\| 1$ implies that $-\|f\| t_j \leq \lambda_{j} (f) \leq \|f\| t_{j}$.
Since $t_{j} = 0$, this forces $\lambda_{j} (f) = 0$.
Splitting a complex valued function into its real and imaginary parts
shows that $\lambda_{j} (f) = 0$ for every $f$.

If $t_{j} > 0$, define $\mu_{j} = t_{j}^{-1} \lambda_{j}$.
This is a positive unital linear functional. Applying $\chi$ to
\eqref{eq:order-zero-identity} yields $\lambda_{j} (f) \lambda_{j} (g) 
= t_{j} \lambda_{j} (f g)$. After division by $t_{j}^{2}$, this becomes 
$\mu_{j} (f) \mu_{j} (g) = \mu_{j} (f g)$. Also $\mu_{j} (\overline{f}) = 
\overline{\mu_{j} (f)}$ by positivity. Thus $\mu_{j}$ is a character of $C (K)$.
It is known that such a character is evaluation at a unique point of $K$.

It follows that, for every $j$ with $t_{j} > 0$, there is a unique
$k_{j} \in K$ such that for $f \in C (K)$, we have 
$\chi (\psi_{j} (f)) = t_{j} f (k_{j})$.
Choose any $k_{j} \in K$ at a zero weight. By \eqref{eq:weights},
$x_{\chi} = [t_{0}, k_{0}; \ldots; t_{d}, k_{d}]$
is a point of $X$, independent of these zero-weight choices.
Both weight cases give the single formula
\begin{equation}\label{eq:character-point}
 \chi (\psi_{j} (f)) = \iota_{j} (f) (x_{\chi}).
\end{equation}
This holds for every $j = 0, \ldots, d$ and every $f \in C (K)$.

Fix a finite list of pairs $(j_{1}, f_{1}), \ldots, (j_{m}, f_{m})$ and for 
$1 \leq r \leq m$, set $a_{r} = \iota_{j_{r}} (f_{r}) \in C (X)$  and
$b_{r} = \psi_{j_{r}} (f_{r}) \in B_{0}$. Let $p$ be a 
complex $*$-polynomial.

For every character $\chi$ of $B_{0}$, by using \eqref{eq:character-point} at
the second equality, we have
\begin{align*}
 \chi \bigl(p (b_{1}, \ldots, b_{m})\bigr)
& = p \bigl(\chi (b_{1}), \ldots, \chi (b_{m})\bigr)\\
& = p \bigl(a_{1} (x_{\chi}), \ldots, a_{m} (x_{\chi})\bigr)\\
& = p (a_{1}, \ldots, a_{m}) (x_{\chi}).
\end{align*}

By Gelfand theorem, the character space of $B_0$ is nonempty 
and for $b \in B_{0}$, we have $\|b\| =\sup_{\chi}|\chi(b)|$.
Therefore
\begin{align}
\| p (b_{1}, \ldots, b_{m})\|
& = \sup_\chi \bigl| p (a_1,\ldots, a_m)(x_\chi)\bigr|\notag\\
& \leq\sup_{x\in X}\bigl|p(a_1,\ldots,a_m)(x)\bigr|\notag\\
& =\| p(a_1,\ldots,a_m)\|_\infty.
 \label{eq:polynomial-bound}
\end{align}

Every $F \in \mathcal{A}$ can be written as $F=p(a_1, \ldots, a_m)$.
Set 
\begin{equation}\label{eq:substitution}
\Phi_{\mathrm{alg}}(F)=p(b_1,\ldots,b_m).
\end{equation}
It can be seen that $\Phi_{\mathrm{alg}}$ is well defined.

For $F, G \in \mathcal{A}$ and $\alpha, \beta \in \mathbb{C}$, we have
\begin{align*}
\Phi_{\mathrm{alg}}(\alpha F+\beta G)
&=\alpha\Phi_{\mathrm{alg}}(F)+\beta\Phi_{\mathrm{alg}}(G),\\
\Phi_{\mathrm{alg}}(FG)
&=\Phi_{\mathrm{alg}}(F)\Phi_{\mathrm{alg}}(G),\\
 \Phi_{\mathrm{alg}}(F^*)&=\Phi_{\mathrm{alg}}(F)^*.
\end{align*}
The constant polynomial $1$ is sent to $1_B$.
Furthermore, we have 
\begin{equation}\label{eq:contractive}
\|\Phi_{\mathrm{alg}}(F)\| \leq \| F\|_\infty
\quad  \mbox{and} \quad \Phi_{\mathrm{alg}}(\iota_j(f))=\psi_j(f).
\end{equation}

Let $F\in C(X)$. Since $\overline{\mathcal{A}} = C (X)$, 
there is $(F_n)_n \in \mathcal{A}$ such that $\lim_{n \to \infty} \|F_n - F\|_\infty = 0$. 
By \eqref{eq:contractive}, we have
\[
\| \Phi_{\mathrm{alg}}(F_n)-\Phi_{\mathrm{alg}}(F_m)\|
 \leq \|F_n - F_m\|_\infty.
\]
Thus the images form a Cauchy sequence in the complete algebra $B_{0}$.
Define
\begin{equation}\label{eq:extension}
 \Phi_0 (F) = \lim_{n \to \infty} \Phi_{\mathrm{alg}}(F_n) \in B_0 \subseteq B.
\end{equation}
Let $(G_n)_{n} \in \mathcal{A}$ and $\lim_{n \to \infty} G_n = F$, then
\[
\|\Phi_{\mathrm{alg}}(F_n) - \Phi_{\mathrm{alg}}(G_n)\|
 \leq \|F_n - G_n\|_\infty
 \leq \|F_n - F\|_\infty +\|G_n - F\|_\infty \to 0,
\]
as $n \to \infty$. Therefore \eqref{eq:extension} is independent of the choice of 
$(F_n)_n$. Taking constant sequences show that $\Phi_0$ extends $\Phi_{\mathrm{alg}}$,
and passage to the limit in \eqref{eq:contractive} implies $\|\Phi_0 (F)\| \leq \|F\|_\infty$.

We check the algebraic properties as follows. If $F_n \to F$ and
$G_n \to G$ in $\mathcal{A}$, then
$\alpha F_n+\beta G_n\to\alpha F+\beta G$ and $F_n^*\to F^*$.
Using the above identities in \eqref{eq:extension} proves
linearity and preservation of adjoints. Also $\|F_n\|_\infty$
is bounded, and
\[
\|F_n G_n - F G\|_\infty
\leq \|F_n\|_\infty \|G_n - G\|_\infty
+\|F_n - F\|_\infty \|G\|_\infty \to 0.
\]
Therefore, we have
\begin{align*}
 \Phi_0 (F G)
 & = \lim_n \Phi_{\mathrm{alg}}(F_n G_n)\\
 & = \lim_n \Phi_{\mathrm{alg}}(F_n)\Phi_{\mathrm{alg}}(G_n)
 = \Phi_0 (F) \Phi_0 (G).
\end{align*}
Since $\Phi_0 (1)=1_B$, this is a unital $*$-homomorphism, and
\begin{equation}\label{eq:desired}
 \Phi_0(\iota_j(f))=\psi_j(f),
\end{equation}
for $j = 0, \ldots, d$ and $f \in C (K)$.
This is \eqref{uniquedmaps}.

It can be seen that the diagonal left action
$K\times X\to X$ is continuous.

If $g \cdot [t, k] = [t, k]$, at least one $t_j$ is positive. Equality in the
join then forces $g k_j = k_j$, so $g=e_K$. Thus the action is free.

For $x = [t, k]$ with $t_j > 0$, we have
\begin{align*}
(\delta_g \iota_j (f)) (x)
& = \iota_j (f) (g^{-1}\cdot x)\\
& = t_j f (g^{-1} k_j)
= \iota_j(\Lt_g f) (x).
\end{align*}
Both sides are zero when $t_j=0$. Thus
\begin{equation}\label{eq:iota-equivariance}
\delta_g \circ \iota_j = \iota_j \circ \Lt_g.
\end{equation}
This is \eqref{ijequivariant}.
\end{proof}

\begin{thm}\label{Zst.Rokdim.Cpt.Zstable} 
Let $A$ be a unital separable C*-algebra. Let $G$ be a second countable 
compact group and let $\alpha \colon G \to \mathrm{Aut}(A)$ be an action 
which has finite Rokhlin dimension with commuting towers.  Suppose there 
exists $ g_0 \in G \setminus \{1\}$ such that $\alpha_{g_0}$ is  approximately 
inner. Then $A \cong A \otimes \mathcal{Z}$.
\end{thm}

\begin{proof}
Apply Lemma \ref{lem:group} to obtain $q:G\to K$ and $h\in G$ such that
$s = q (h)$ has order $n \geq 2$ and $\beta = \alpha_h$ is approximately
inner. By applying Definition \ref{def finite Rdim}, we obtain $d + 1$ equivariant
cpc order zero maps $\varphi_0, \ldots, \varphi_d \colon C (G) 
\to A_{\infty, \alpha} \cap A'$, such that $\sum_{j = 0}^d \varphi_j (1) = 1$.
By Lemma \ref{lem:pullback}, the maps $\psi_j(f)=\varphi_j(f\circ q)$ 
have the same properties as $\varphi_j$ for $j = 0, \ldots, d$, and satisfy 
\eqref{eq:psi-equiv}. Apply Lemma \ref{join} with $X = K^{*(d + 1)}$ to 
obtain a unital homomorphism
\[
\Phi_0 \colon C (X) \to A_{\infty, \alpha} \cap A'.
\]
Let $T (x) = s \cdot x$ and $\sigma (f) = f \circ T^{-1}$. Then, $T$
generates a free $\mathbb{Z}_n$-action and we have
\begin{equation}\label{eq:unital-Phi0-equiv}
\beta_\infty \Phi_0 = \Phi_0 \sigma.
\end{equation}

By Lemma 1.4(2) of \cite{hirsh}, applied to the constant copy of
$A$, we get $u \in U(A_\infty)$ such that for $a \in A$
\begin{equation}\label{eq:unital-u}
u a u^* = \beta (a).
\end{equation}
By applying Lemma \ref{lem:reindex-unital} to $S = \{u\}$, we can replace
$\Phi_0$ by $\Phi := R \Phi_0 \colon C(X) \to A_{\infty, \alpha} \cap A'$, so 
that $\Phi$ is still a unital equivariant homomorphism satisfying $[\Phi (C (X)), u] = 0$. 
In particular, $\beta_\infty\Phi=\Phi\sigma$.

The algebra $E=C^*(A,\Phi(C(X)))\subseteq A_\infty$ is separable.
Apply Lemma~1.4(2) of \cite{hirsh} again to get
$v\in U(A_\infty)$ such that for $x \in E$, we have
$v x v^* = \beta_\infty (x)$.
Set $w = u^* v$. By using \eqref{eq:unital-u}, for $a\in A$ we have
\[
w a w^* = u^* \beta (a) u = a,
\]
so $w\in A_\infty\cap A'$. For $f \in C(X)$,
\begin{align*}
w \Phi (f) w^*
& = u^* \beta_\infty (\Phi (f)) u\\
& = u^* \Phi (\sigma (f)) u
 = \Phi (\sigma (f)).
\end{align*}
Thus $(\Phi,w)$ is a unital covariant representation and induces a
unital homomorphism
\[
C(X) \rtimes_\sigma \mathbb{Z} \to A_\infty \cap A'.
\]
By Proposition 1.3 of \cite{hirsh}, the image of the above map
is a nonzero unital quotient of an $n$-homogeneous algebra.
Hence $A_\infty \cap A'$ contains a unital subhomogeneous algebra 
without characters. Lemma 1.2 of \cite{hirsh} implies that 
$A \cong A \otimes \mathcal{Z}$.
\end{proof}

\section{The tracial Rokhlin property with comparison and tracial
\texorpdfstring{$\mathcal{Z}$}{Z}-stability} \label{TRPTZst}
In this section, we generalize Theorem 2.1 of \cite{hirsh} to the case 
when the acting group is compact, the action has the tracial Rokhlin 
property with comparison, and without assuming stable rank one.
We could not generalize the method of proof of Theorem 2.1, which for 
proving tracial $\mathcal{Z}$-stability, Lemma 2.9 of that paper is the main 
key.

Instead, we use the idea of Cuntz-null sequences of \cite{FLL}.
Here, we denote the quotient map by 
$\pi_{\infty} \colon \ell^{\infty} (\mathbb{N}, A) \to A_{\infty}$.

Define
\begin{equation}  \label{eq:Jdef}
 J = \{z \in A_\infty \colon z^{*} z \precsim_{A_\infty} a, \ \text{for all}\  a 
 \in A_+ \setminus \{0\}\}.
\end{equation}
This is the sequence algebra version of the Cuntz-null ideal considered in Propositions 
3.3-3.5 of \cite{FLL}. We denote the related quotient map by $q \colon A_\infty \to 
A_\infty / J$.

\begin{lem} \label{lem:Jideal}
Let $A$ be a simple separable unital infinite dimensional C*-algebra.
Consider the ideal $J$ as in \eqref{eq:Jdef}. Let  $b\in (A_{\infty})_+$. Then 
$ b \in J$ if and only if $b \precsim_{A_{\infty}} a$ for every $a \in A_+ \setminus \{0\}$.
\end{lem}

\begin{proof}
This is Proposition 3.3 of \cite{FLL}.
\end{proof}

We first recall definitions of tracial $\mathcal{Z}$-stability, strongly tracially 
approximately inner, and the tracial Rokhlin property with comparison.

\begin{dfn} [Definition 2.1
of \cite{ho}]\label{def:tZA}
Let $A$ be a unital C*-algebra. We say that $A$ is \emph{tracially $\mathcal{Z}$-absorbing} 
(or \emph{tracially $\mathcal{Z}$-stable}) if $A \neq \mathbb{C}$ 
and for any $n \in \N$, for any $x \in A_+ \setminus \{0\}$, 
for any $\varepsilon>0$ and for any finite set $F \subseteq A$, there
exists a completely positive contractive order zero map $\varphi \colon M_n \to A$ such that 
the following hold.
\begin{enumerate}
\item 
$1 - \varphi (1) \precsim_A x$.
\item 
For any $y \in M_n$ with $\|y\| = 1$ and any $a \in F$,
we have $\| \varphi (y) a - a \varphi (y)\| < \varepsilon$.
\end{enumerate}
\end{dfn}

\begin{dfn} [Definition 4.2 of \cite{phillips}]
\label{def:STAI}
Let $A$ be a simple separable unital infinite dimensional C*-algebra and let
$\alpha \in \mathrm{Aut} (A)$. We say that
$\alpha$ is \emph{strongly tracially approximately inner} if for every finite set
$F \subseteq A$, 
every $\varepsilon>0$, and every positive element
$x \in A$ with
$\|x\| = 1$, there exist a projection
$e \in A$ 
and a partial isometry
$v \in A$ 
such that:
\begin{enumerate}
\item  
$v^{*} v = e$ and $v v^{*} = \alpha (e)$.
\item 
$ \| e a - a e \| < \varepsilon$ for all
$a \in F$.
\item 
$ \| v e a e v^* - \alpha (e a e) \| < \varepsilon$ 
for all $a \in F$.
\item 
$1 - e$ is Murray-von Neumann equivalent to a projection in $xAx$.
\item 
$\| e x e \| > 1 - \varepsilon$.
\end{enumerate}
\end{dfn}

\begin{dfn} [Definition 2.4 of \cite{mp1}]\label{traR}
Let $A$ be a simple separable unital infinite dimensional C*-algebra
and let $\alpha \colon G \to \Aut (A)$ be an action of a second countable 
compact group $G$ on $A$. The action $\alpha$ has the \emph{tracial 
Rokhlin property with comparison} if for every finite set $F \subseteq A$, 
every finite set $S \subseteq C (G)$, every $\varepsilon > 0$, every 
$x \in A_{+} \setminus \{ 0 \}$ with $\|x\| = 1$, and every $y \in 
(A^{\alpha})_{+} \setminus \{ 0 \}$, there exist a projection $p \in A^{\alpha}$ 
and a unital completely positive map $\varphi \colon (C (G), \mathtt{Lt}) \to 
(p A p, \alpha)$ such that the following hold.
\begin{enumerate}
\item\label{Item_893_FS_equi_cen_multi_approx}
$\varphi$ is an $(S, F, \varepsilon)$-approximately
equivariant central multiplicative map
(Definition 1.3 of \cite{hp}):
\begin{enumerate}
\item \label{ecma_1} 
$\| \varphi (x y) - \varphi (x) \ph (y) \| < \varepsilon$ for all $x,y \in S$;
\item \label{ecma_2} 
$\| \varphi (x) a - a \varphi (x) \| < \varepsilon$ for all $x \in S$ and $a \in F$;
\item \label{ecma_3} 
$\sup_{g \in G} \| \varphi (\mathtt{Lt}_g (x)) - \alpha_g (\varphi (x)) \|
< \varepsilon$ for all $x \in S$.
\end{enumerate}
\item \label{1_pxcompactsets}
$1 - p \precsim_{A} x$.
\item \label{1_pycompactsets}
$1 - p \precsim_{A^{\alpha}} y$.
\item \label{1_ppcompactsets}
$1 - p \precsim_{A^{\alpha}} p$.
\item \label{pxp}
$\|p x p \| > 1 - \varepsilon$.
\end{enumerate}
\end{dfn}

\begin{lem}\label{lem:coinitial}
Let $A$ be a simple separable unital infinite dimensional
C*-algebra. There is a sequence $(c_k)_{k \geq 1}$ in $A_+$ with
$\|c_k\| = 1$ for every $k$, such that for every $a \in A_+ \setminus \{0\}$
there is $N (a) \in \mathbb{N}$ such that for all $k \geq N(a)$
we have $c_k \precsim_A a$.
\end{lem}

\begin{proof}
Choose a dense sequence $(a_j)_j$ in the positive unit sphere of $A$.
The elements $(a_j - \frac{1}{2})_+$ are nonzero. Now, we can
choose $c_k \in A_+ \setminus \{0\}$ such that
$c_k \precsim_A (a_j - \frac{1}{2})_+$,
where $1 \leq j \leq k$.
Given $a \in A_+ \setminus \{0\}$, there is $j \in \mathbb{N}$ such that
$\| a_j - \frac{a}{\|a\|}\| < \frac{1}{2}$. This gives
$(a_j - \frac{1}{2})_+ \precsim_A \frac{a}{\|a\|} \sim_A a$,
for all $k \geq j$. Hence, we have $c_{k} \precsim_A a $.
\end{proof}

\subsection{From large corner with approximation properties to quotient
with exact properties and conjugation by unitaries}\label{sec:relative}
This subsection converts approximation relations coming from the tracial 
Rokhlin property with comparison and strongly tracially approximate innerness
into exact algebraic relations in the quotient $A_{\infty} /J$. 

Also, by Lemma \ref{lem:implement} below, a partial isometry implementing 
the automorphism on a large corner becomes a unitary implementer
when its error projections vanish in $A_{\infty} /J$.

\begin{lem}\label{lem:relativeR}
Let $A$ be a simple separable unital infinite dimensional stably finite 
C*-algebra. Let $G$ be a second countable compact group.  Let 
$\alpha \colon G \to \mathrm{Aut}(A)$ be  an action which has the 
tracial Rokhlin property with comparison. For every separable C*-subalgebra 
$S \subseteq A_\infty / J$, there is a unital homomorphism
\[
 \Phi \colon C(G ) \to (A_\infty / J) \cap A' \cap S'
\]
such that $\alpha_s (\Phi (f)) = \Phi (\Lt_s f)$ for $s \in G$ and
$f\in C(G)$.
\end{lem}

\begin{proof}
Let $(c_m)_{m \in \mathbb{N}}$ be given by Lemma \ref{lem:coinitial}. 
Therefore, we have $c_m \in A_+ \setminus\{0\}$ with $\|c_m\| = 1$,
such that for all $a \in A_+ \setminus\{0\}$ there is $N (a) \in 
\mathbb{N}$ such that for all $m \geq N(a)$, we have $c_m \precsim_A a$.
Choose a dense sequence $(s^{(j)})_j$ in the unit ball of $S$. Because 
$q \pi_\infty \colon \ell^\infty (A) \to A_\infty / J$ is a surjective quotient map, 
we can find bounded representatives such that $s^{(j)} = q ([(s_m^{(j)})_m])$ 
and $\sup_m \|s_m^{(j)}\| \leq 2$. Choose dense sequences $(a_j)_j$ in the
unit ball of $A$ and $(f_j)_j$ in the unit ball of $C(G)$.

For each $m \in \mathbb{N}$, apply Definition \ref{traR} with 
$F_m=\{a_1,\ldots,a_m,s_m^{(1)},\ldots,s_m^{(m)}\}$ in place of $F$, 
$E_m=\{f_1,\ldots,f_m\}$ in place of $S$, $\frac{1}{m}$ in place of 
$\varepsilon$, $c_m$ in place of $x$, and $y =1$. We obtain the resulting 
projection $p_m\in A^\alpha$ and unital completely positive map $\varphi_m 
\colon C (G) \to p_m A p_m$, satisfying conditions in Definition \ref{traR}.

Define a map $\Psi : C (G) \to A_\infty$, by
\[
\Psi (f) = \pi_\infty ((\varphi_m (f))_m) = [(\varphi_m(f))_m]
\]
and set $\Phi = q \Psi$. We can see that $\Phi$ is the desired map as in the 
statement of the Lemma. In the following we briefly show its properties.
It is immediate that $\Phi (f) \in A_\infty / J$. Fix $i, j \in \mathbb{N}$. 
For every $m \geq \max \{i, j\}$, we have $f_i, f_j \in E_m$. By approximate 
multiplicativity of $\varphi_m$, Definition \ref{traR} (\ref{ecma_1}), we have 
\[
\| \varphi_m (f_i f_j) - \varphi_m (f_i) \varphi_m (f_j) \| < \frac{1}{m}.
\]
Hence, $\lim_{m \to \infty} \| \varphi_m (f_i f_j) - 
\varphi_m (f_i) \varphi_m (f_j) \| = 0$. It follows that $\Psi (f_i f_j) = 
\Psi (f_i) \Psi (f_j)$. Now, a straightforward calculation shows that $\Psi (f g) 
= \Psi (f) \Psi (g)$ for all $f, g\in C(G)$. Therefore, $\Psi$ is a homomorphism,
which yields that $\Phi$ is a homomorphism.

By the same reason as above, we have $\Psi (f) a = a \Psi (f)$ for all $a \in A$ 
and $f \in C (G)$. Now, applying $q$ yields that $\Phi (f) \in A'$. Similarly,
it can be seen that $\Phi (f) \in S'$ and $\alpha_s (\Phi (f)) = \Phi (\Lt_s f)$
for all $s \in G$ and $f \in C(G)$.

Set $p = [(p_m)_m]$. Then $\Psi (1) = p$ and $1 - p_m \precsim_A c_m$. 
By using Lemma \ref{lem:coinitial}, it can be seen that $1 - p \in J$. Thus 
$q (p) = 1_{A_\infty / J}$ and so we have $\Phi (1) = q (\Psi (1)) = 1_{A_\infty / J}$.
\end{proof}

\begin{lem}\label{lem:implement}
Let $A$ be a simple separable unital infinite dimensional C*-algebra.
Let $G$ be a second countable compact group   and let $\alpha \colon 
G \to \mathrm{Aut}(A)$ be an action such that  $\alpha_{g}$ is strongly 
tracially approximately inner for some nontrivial $g \in G$. Set $\alpha_g = 
\beta$ For every separable C*-subalgebra $T \subseteq A_\infty / J$, 
there is a unitary $V \in A_\infty / J$ such that $V t V^* = \beta (t)$ for all 
$t \in T$.
\end{lem}

\begin{proof}
Choose a dense sequence $(t_j)_j$ in the unit ball of $T$ and 
choose representatives $t_j = q ([(a_{j, m})_m])$ with 
$\sup_m \|a_{j, m}\| \leq 2$. Let $(\varepsilon_m)_{m \in \mathbb{N}}$
be a decreasing sequence such that $\lim_{m \to \infty} \varepsilon_m = 0$
and also fix a sequence $(c_m)_{m \in\mathbb{N}}$ provided
by Lemma \ref{lem:coinitial}. For every $m \in \mathbb{N}$, apply
Definition \ref{def:STAI} to $\{a_{1, m}, \ldots, a_{m, m}\}$ in place of $F$, 
$\varepsilon_m >0$ in place of $\varepsilon$, and $\beta^{-1}(c_m)$.
We obtain a projection $e_m$ and a partial isometry $v_m$ that 
satisfy the following:
\begin{enumerate}
\item
 $v_m^* v_m = e_m$ and $v_m v_m^* = \beta (e_m)$.
\item
$\| e_m a_{j,m} - a_{j,m} e_m \| < \varepsilon_m$.
\item
$\|v_m e_m a_{j, m} e_m v_m^* - \beta (e_m a_{j, m} e_m)\| < \ep_m$
for $1\leq j \leq m$.
\item \label{1_e_c_m}
$1 - e_m \precsim_A \beta^{-1} (c_m)$
\end{enumerate}

The bounded sequences $(e_m)$ and $(v_m)$ define elements
$e = [(e_m)_m]$ and $w = [(v_m)_m]$ in $A_\infty$, such that 
$w^* w = e$ and $w w^* = \beta (e)$. For every $a \in A_+ \setminus \{0\}$,
by Lemma \ref{lem:coinitial}, there is $N (a)$ such that
$c_m \precsim_A a$ for all $m \geq N (a)$. For each $\eta>0$
and every such $m$, we have
\[
 (1 - e_m - \eta)_+ \precsim_A 1 - e_m \precsim_A c_m \precsim_A a.
\]
It can be seen that $1 - e\in J$. Also, it can be seen that $\beta (J) =J$, 
so we have $1 - \beta (e) = \beta (1 - e) \in J$. Equivalently, for 
$ a\in A_+ \setminus \{0\}$ and all sufficiently large $m$,
\[
\beta (1 - e_m) \precsim_A \beta (c_m) \precsim_A a.
\]

Consequently, $V :=q (w)$ is a unitary in $A_\infty / J$, since $V^* V = q (e) 
= 1_{A_\infty / J}$ and $V V^* = q (\beta (e)) = 1_{A_\infty / J}$.

Now, fix $j$, for all $m\ge j$, we have
\begin{equation}
\begin{split}
\| v_m a_{j, m} - \beta (a_{j, m}) v_m \|
& \leq 2 \| e_m a_{j,m} - a_{j,m} e_m\| \\
& + \| v_m e_m a_{j, m} e_m v_m^*
- \beta (e_m a_{j, m} e_m)\| \\
& < 3 \varepsilon_m.
\end{split}
\label{eq:implement-error}
\end{equation}
Now, by setting $b_j = [(a_{j, m})_m]$, we have $w b_j = \beta (b_j) w$ 
in $A_\infty$. Also, we have $q (\beta (b)) = \beta (q (b))$ for $b \in A_\infty$. 
By applying $q$ and then multiplying by $V^*$, we obtain
$V t_j = \beta (t_j) V$ and $V t_j V^* = \beta (t_j)$.

To extend the equality from $(t_j)_j$ to all of $T$, let $t \in T$ with $\|t\| \leq 1$. 
Density supplies indices $j(k)$ such that $\|t - t_{j (k)}\| \to 0$. Since $V$ is 
unitary and $\beta$ is an automorphism of $A_\infty / J$,
\begin{align*}
\| V t V^* - \beta(t)\|
& \leq \| V (t - t_{j (k)}) V^*\|
+\| V t_{j (k)} V^* - \beta (t_{j (k)})\|
+\| \beta (t_{j (k)} - t)\| \\
& = 2 \| t - t_{j (k)}\| \to 0.
\end{align*}
Therefore $V t V^* = \beta (t)$ on the closed unit ball of $T$.
For arbitrary nonzero $t \in T$, apply this equality to
$\frac{t}{\|t\|}$ and multiply by $\|t\|$.
\end{proof}

The following is an adaptation of the two-implementer construction in the
proof of Theorem~1.5 of \cite{hirsh}. We bring it here, because the implementers 
here are obtained in $A_\infty / J$, using strong tracial approximate innerness, 
and an additional relative commutant.

\begin{lem} \label{lem:covariant}
Let $A$ be a simple separable unital infinite dimensional stably finite
C*-algebra. Let $G$ be a second countable compact group and
let $\alpha \colon G \to \mathrm{Aut}(A)$  be an action which 
has the tracial Rokhlin property with comparison such that 
$\alpha_{g}$ is strongly tracially approximately inner
for some nontrivial $g \in G$. Then, for every separable C*-subalgebra 
$S \subseteq A_\infty / J$, there is a unital homomorphism
\[
C(G) \rtimes_{\Lt_g} \mathbb{Z} \to (A_\infty / J) \cap A' \cap S'.
\]
\end{lem}

\begin{proof}
Replace $S$ by $C^*(1, S)$. Apply Lemma \ref{lem:implement}
to choose $V \in A_\infty / J$ implementing $\beta$ on $C^*(A, S)$.
Apply Lemma \ref{lem:relativeR} with $C^*(S, V)$ in place of
$S$, obtaining 
\[
\Phi \colon C(G ) \to (A_\infty / J) \cap A' \cap C^*(S, V)',
\]
whose range also commutes with $V$.
Use Lemma \ref{lem:implement} once more to choose $W$
implementing $\beta$ on $C^*(A, S, \Phi(C(G)))$.

Set $U = V^* W$. For $b \in A \cup S$,
\[
U b U^* = V^* \beta (b) V = b.
\]
Thus $U \in Q \cap A' \cap S'$. For $f \in C(G)$, by using commutation of $V$ 
with the entire range of $\Phi$, we have
\[
U \Phi (f) U^*
= V^* W \Phi (f) W^* V
= V^* \beta (\Phi (f)) V
= V^* \Phi (\Lt_g f) V
= \Phi (\Lt_g f).
\]
The universal property of the full crossed product
implies the desired unital homomorphism.
\end{proof}

\subsection{The tracial Rokhlin property with comparison and 
embedding of \texorpdfstring{$\mathcal{Z}$}{Z} into a quotient}\label{sec:centralZ}
The purpose of this subsection is to prove Theorem \ref{prop:centralZ}. 

\begin{lem}\label{lem:sphere}
Let $G$ be a compact Hausdorff group which is acting on $C (G)$ by 
left translation $\Lt$. Let $g \in G \setminus \{1\}$. Then there exist an 
integer $d \geq 1$, a scalar $\lambda \in \mathbb{T} \setminus\{1\}$, 
and a continuous map $r \colon  G\to S^{2d-1}$ such that $r(gk)=\lambda r(k)$
for all $k\in G$. Its pullback is a unital $*$-homomorphism $ r^* \colon 
C (S^{2d - 1}) \to C(G)$, such that $ r^* (f) = f \circ r$ and satisfies 
$\Lt_g \circ r^* = r^*\circ \sigma$, where $\sigma (f) (z) = 
f (\lambda^{-1}z)$ for $z \in S^{2d-1}$.
\end{lem}

\begin{proof}
Let $g \in G \setminus \{1\}$. Since $G$ is a compact group, by
Peter-Weyl theorem, there exists a finite dimensional irreducible representation
$\pi \colon G \to U (\mathcal{H})$ such that $\pi (g) \neq 1$. The unitary 
matrix $\pi (g)$ has an eigenvalue $\lambda \neq 1$. Choose a unit row 
eigenvector $\xi$ with $\xi \pi (g) = \lambda \xi$. The map
\[
r (k) = \xi \pi (k) \in S^{2 d - 1}
\]
is continuous and satisfies $r (g k) = \lambda r (k)$.
Its pullback is unital, and
\[
(\Lt_g (r^* f)) (k)
= f (r (g^{-1} k))
= f (\lambda^{-1} r (k))
= (r^* (\sigma f)) (k).
\]
\end{proof}

Lemma \ref{lem:finite-lambda} and Lemma \ref{lem:infinite-lambda} 
record consequences of known results for scalar rotation and related 
crossed product. We include the geometric identifications and verify 
the hypotheses needed for our application. 

\begin{lem}\label{lem:finite-lambda}
Let $d\ge1$ and $\ell\ge2$ be integers, and let $\lambda \in \mathbb{T}$
have order $\ell$. Let $\sigma^\lambda  \colon C(S^{2d-1}) \to C(S^{2d-1})$ 
be an automorphism given by $\sigma^\lambda (f) (z) = f (\lambda^{-1}z)$.
Then $C(S^{2d-1})\rtimes_{\sigma^{\lambda} } \mathbb{Z}$ is $\ell$-homogeneous, 
in particular, it has no characters and $(C(S^{2d-1}) \rtimes_{\sigma^\lambda} 
\mathbb{Z})^{\otimes\infty}$ is $\mathcal{Z}$-stable.
\end{lem}

\begin{proof}
Scalar multiplication by $\lambda$ is a free
action of $\mathbb{Z}/\ell \mathbb{Z}$ on $S^{2d-1}$. 
Apply Proposition 1.3 of \cite{hirsh}  to this free
$\mathbb{Z} / \ell \mathbb{Z}$-action. It follows that
$C(S^{2d-1})\rtimes_{\sigma^\lambda} \mathbb{Z}$ is 
$\ell$-homogeneous. Since $\ell \geq 2$, it has no characters. 
In particular $C(S^{2d-1})\rtimes_{\sigma^\lambda}
\mathbb{Z}$ is subhomogeneous without characters. Its 
infinite tensor power contains its first factor.
Now, by Theorem 1.1 of \cite{dt}, we have $(C(S^{2d-1})
\rtimes_{\sigma^\lambda} \mathbb{Z})^{\otimes \infty} 
\otimes \mathcal{Z} \cong (C(S^{2d-1})\rtimes_{\sigma^\lambda} 
\mathbb{Z})^{\otimes\infty}$.
\end{proof}

\begin{lem}\label{lem:fiber-dynamics}
Let $X$ and $Y$ be compact metrizable spaces, with $\mathrm{dim} (X) 
< \infty$. Let $\pi \colon Y \to X$ be a continuous surjection 
and let $h \colon Y \to Y$ be a homeomorphism with $\pi \circ h = \pi$.
For every $x \in X$, suppose that $Y_x = \pi^{-1} (x)$ is infinite,
has finite covering dimension, and  $h|_{Y_x}$ is minimal.
Set $\alpha (f) = f \circ h^{-1}$ and $E = C (Y) \rtimes_\alpha \mathbb{Z}$.
Then $E \otimes \mathcal{Z} \cong E$.
\end{lem}

\begin{proof}
Pullback along $\pi$ provides a unital injective homomorphism
$C (X) \to C (Y)$. Its range is fixed by $\alpha$, so it is central
in $E$ and makes $E$ a separable unital $C (X)$-algebra.
Fix $x \in X$, and put $I_x = \{f \in C(Y)\colon f|_{Y_x} = 0\}$.
Then, it can be seen that $I_x = \overline{(C_0 (X \setminus \{x\}) 
\circ \pi) C (Y)}$. The ideal of $E$ generated by $I_x$
is therefore $\overline{C_0 (X \setminus \{x\}) E}$.
Now, by using Proposition 3.19 of \cite{W}, we can
identify the fiber with $ E_x \cong C (Y_x)\rtimes_{\alpha_x} \mathbb{Z}$
where $\alpha_x (f) = f \circ (h|_{Y_x})^{-1}$.
By Corollary 3.4 of \cite{twminimal}, every $E_x$ is $\mathcal{Z}$-stable.
The algebra $\mathcal{Z}$ is $K_1$-injective and strongly self-absorbing 
\cite[Example~1.14(iv)]{tw}, so Theorem 4.6 of \cite{HRW} implies that 
$E \otimes \mathcal{Z} \cong E$.
\end{proof}

\begin{lem}\label{lem:infinite-lambda}
Let $d \geq 1$ be an integer and let $\lambda \in \mathbb{T}$ have infinite
order. Let $\sigma^\lambda  \colon C (S^{2 d - 1}) \to C (S^{2 d - 1})$ be a 
automorphism given by $\sigma^\lambda  (f) (z) = f (\lambda^{-1}z)$.
Then $C (S^{2 d - 1})\rtimes_{\sigma^{\lambda}} \mathbb{Z}$ is 
$\mathcal{Z}$-stable.
\end{lem}

\begin{proof}
Apply Lemma \ref{lem:fiber-dynamics} to $Y = S^{2 d - 1}$, 
$X = \mathbb{CP}^{d-1}$, the Hopf map $\pi = \pi_H$, 
and the scalar rotation homeomorphism $h$. It can be seen that 
$\pi_H (h(z)) =\pi_H (z)$, for $x \in X$, $Y_x = \pi_H^{-1}(x)$ is 
homeomorphic to the circle, and the restriction of $h$ is minimal. 
\end{proof}

\begin{lem}\label{lem:tensorcopies}
Let $Q$ be a unital C*-algebra, let $A \subseteq Q$ be
a unital C*-subalgebra, and let $E$ be a separable unital
nuclear C*-algebra. Suppose that for every separable
C*-subalgebra $S \subseteq Q$ there is a unital
$*$-homomorphism $E \to Q \cap A' \cap S'$.
Then there exists a unital $*$-homomorphism
$E^{\otimes \infty} \to Q \cap A'$.
\end{lem}

\begin{proof}
Set $S_0 = \mathbb{C} 1_Q$. Choose $\varphi_1 \colon E\to Q \cap A' \cap S_0'$. 
Now, set $S_k = C^* (1_Q, \varphi_1 (E), \ldots, \varphi_k (E))$ and 
choose $\varphi_{k + 1} \colon E \to Q \cap A' \cap S_k'$.
For each $k$, the product formula
\[
x_1 \otimes \cdots \otimes x_k
\to \varphi_1 (x_1) \cdots \varphi_k (x_k)
\]
defines a homomorphism on the tensor product, since the
ranges commute. The homomorphisms are unital and
compatible with the connecting maps $x \mapsto x \otimes 1$.
They therefore induce a unital homomorphism on the inductive
limit $E^{\otimes\infty}$.
\end{proof}

\begin{thm}\label{prop:centralZ}
Let $A$ be a simple separable unital infinite dimensional stably finite
C*-algebra. Let $G$ be a second countable compact group 
and let $\alpha \colon G \to \mathrm{Aut} (A)$ be an action with 
the tracial Rokhlin property with comparison such that $\alpha_g$ is 
strongly tracially approximately inner for some nontrivial $g \in G$.
Then, there exists a unital injective $*$-homomorphism
$\rho \colon \mathcal{Z} \to (A_\infty / J) \cap A'$.
\end{thm}

\begin{proof}
Combine Lemmas \ref{lem:covariant} and \ref{lem:sphere}.
For every separable $S\subseteq A_\infty / J$, their covariant
representations provide a unital homomorphism
$C (S^{2 d - 1})\rtimes_{\sigma^{\lambda}}
 \mathbb{Z} \to (A_\infty / J) \cap A' \cap S'$.
If $\lambda$ has finite order, apply Lemma \ref{lem:tensorcopies}, 
followed by Lemma \ref{lem:finite-lambda}, and compose 
the resulting maps. If $\lambda$ has infinite order, 
take $S = \mathbb{C}1$ and use Lemma \ref{lem:infinite-lambda}.
\end{proof}

\subsection{Tracial \texorpdfstring{$\mathcal{Z}$}{Z}-stability and embedding 
of \texorpdfstring{$\mathcal{Z}$}{Z} into a quotient}
The main result of this subsection is Theorem \ref{thm:tracially-Z-abs}. 
We get our result by giving a new characterization of tracial $\mathcal{Z}$-stability, 
as an intermediate technical step, see Proposition \ref{prop:quotient-to-tracial} 
and Proposition \ref{prop:tracial-to-quotient} below.

\begin{lem}\label{lem:central-lift}
Let $A$ be a simple separable unital infinite dimensional 
C*-algebra. Suppose $\rho \colon \mathcal{Z} \to (A_\infty / J) \cap A'$ is a 
unital homomorphism. There are a positive contraction $h \in J \cap A'$ 
and a cpc order zero map $\eta \colon \mathcal{Z} \to A_\infty \cap A'$
such that $\eta (1) = 1_{A_\infty } - h$ and $q \eta = \rho$.
Moreover $h$ commutes with the range of $\eta$.
\end{lem}

\begin{proof}
Apply Proposition 4.5(ii) of \cite{KR} with
$B=A_\infty$, $\sigma$-ideal $J$, separable subalgebra $C=A$, 
domain $D=\mathcal{Z}$, and homomorphism $\rho \colon D \to q (C)'\cap 
(A_\infty / J)$. Then, we have a homomorphism $\kappa \colon C_0 ((0,1]) 
\otimes \mathcal{Z} \to A_\infty \cap A'$, given by
$q \bigl (\kappa (\id_{(0,1]} \otimes z) \bigr) = \rho (z)$.
By using Corollary 4.1 of \cite{WZ}, we have a
cpc order zero map $\eta (z) = \kappa (\id_{(0, 1]} \otimes z)$.
Set $h = 1 - \eta(1)$. It can be seen that $0 \leq h \leq 1$,
and $q \eta (1) = \rho (1) = 1_{A_\infty / J}$ implies that $h \in J$.
Also $h\in A'$, and $h$ commutes with $\eta (\mathcal{Z})$
because $\id_{(0, 1]} \otimes 1$ commutes with
$\id_{(0, 1]}\otimes z$. 
\end{proof}

\begin{lem}\label{lem:Theta}
Let $A$, $h$, and $\eta$ be as in Lemma \ref{lem:central-lift}, and set
$t=1-h$. There is a cpc order zero map
$\Theta \colon A \otimes \mathcal{Z} \to A_\infty$ given by
$\Theta(a\otimes z)=a\eta(z)$, such that the following holds:
\begin{enumerate}  \label{eq:Theta}
\item \label{T_1_t}
$\Theta (1) = t$
\item \label{T_a_1_ta}
$\Theta (a \otimes 1) = t a$
\item \label{T_y_b}
$[\Theta (y), b] = \Theta ([y, b \otimes 1]),$
\end{enumerate}
where $a, b\in A$ and $y\in A \otimes \mathcal{Z}$.
\end{lem}

\begin{proof}
Let $K = C_0 ((0, 1]) \otimes \mathcal{Z}$. By using Corollary~4.1
of \cite{WZ}, we get a homomorphism $\kappa\colon K \to A_\infty$ 
corresponding to $\eta$, given by $ \kappa (\id_{(0, 1]} \otimes z) = \eta (z)$.
The cone is generated by $\id_{(0,1]}\otimes \mathcal{Z}$, so
$\kappa (K) = C^*(\eta (\mathcal{Z}))$ and its range commutes with $A$.
The universal property of the maximal tensor product provides a homomorphism
$\chi \colon A\otimes K \to A_\infty$, given by $\chi(a\otimes k)=a\kappa(k)$.

Identify $A \otimes K$ with $C_0 ((0, 1]) \otimes (A \otimes \mathcal{Z})$, 
the map $j \colon A \otimes \mathcal{Z} \to A \otimes K$ given 
by $j (y) (s) = s y$ is cpc. If $y_1, y_2 \geq 0$ and $y_1 y_2=0$, then 
$j (y_1) (s) j (y_2) (s) = s^2 y_1 y_2 = 0$. Hence, $j$ is an order zero map. 
Set $\Theta = \chi \circ j$. It has the stated elementary-tensor formula 
and is a cpc order zero map. Two identities \eqref{T_1_t} and \eqref{T_a_1_ta} 
follow from $\eta (1) = t$. The identity \eqref{T_y_b} on elementary 
tensors follows from $[\eta(z),b]=0$, and then on all of 
$A\otimes\mathcal{Z}$ by linearity and continuity.
\end{proof}

\begin{lem}\label{lem:ozCu}
Let $D$ and $E$ be unital $C^*$-algebras and let $\Lambda \colon D \to E$ 
be a cpc order zero map. If $a, b\in D_+$ and $a \precsim_D b$,
then $\Lambda (a) \precsim_E \Lambda (b)$.
\end{lem}

\begin{proof}
This is Corollary 4.5 of \cite{WZ}, which says that a cpc
order zero map induces an order preserving map on the Cuntz
semigroup. 
\end{proof}

\begin{lem}\label{lem:matrixlift}
Let $A$ be a C*-algebra. Every cpc order zero map $\theta 
\colon M_n \to A_\infty$ has cpc order zero coordinate lifts 
$\theta_m \colon M_n \to A$, given by $ \theta(x)=[(\theta_m(x))_m]$.
\end{lem}

\begin{proof}
By using Corollary~4.1 of \cite{WZ} and projectivity of the 
matrix cone of Theorem 10.2.1 of \cite{Loring}, the homomorphism 
corresponding to $\theta$ lifts through $\pi_\infty \colon 
\ell^\infty(\mathbb{N}, A) \to A_\infty$ and its coordinate 
homomorphisms correspond to the required maps $\theta_m$.
\end{proof}

\begin{lem}\label{lem:uniform}
Let $A$ be a separable C*-algebra. Let $\theta_m \colon M_n \to A$ 
be cpc maps and define $\theta \colon M_n\to A_\infty$ by 
$\theta (x) = [(\theta_m (x))_{m \geq 1}]$. 
Let $F \subseteq A$ be a finite set and $r \geq 0$. Suppose for $b \in F$ and 
$\| x\| \leq 1$ we have $\| [\theta(x), b]\| \leq r$. Then, for every 
$\gamma>0$, there exists $N \in \mathbb{N}$ such that for all 
$m \geq N$ and $b \in F$, we have $\sup_{x \in M_n, \| x\| \leq 1} 
\|[\theta_m(x), b]\| < r + \gamma$.
\end{lem}

\begin{proof}
Set $M=\max(\{1\}\cup\{\norm b:b\in F\})$.
The closed unit ball of $M_n$ is compact, so we can choose a finite
$\frac{\gamma}{4M}$-net $E$ in $M_n$. For each $y \in E$ and $b\in F$,
\[
\limsup_m \|[\theta_m (y), b]\|
= \|[\theta (y), b]\| \leq r.
\]
By finiteness, there is $N \in \mathbb{N}$ such that for all $m \geq N$, we have
$\|[\theta_m (y), b]\|  =\|[\theta (y), b]\| \leq r + \frac{\gamma}{2}$.
If $\|x\| \leq1$, choose $y \in E$ with $\|x - y\|<\frac{\gamma}{4M}$.
We have
\[
\|[\theta_m (x), b]\|
\leq \|[\theta_m (y), b]\| + 2\| b\| \|x - y\|
< r + \gamma.
\]
\end{proof}

\begin{lem}\label{lem:cutoff}
Let $D$ and $E$ be unital $C^*$-algebras,
let $\theta \colon D \to E$ be a cpc order zero map, and $0 < \delta < 1$.
There is a cpc order zero map $\widehat{\theta} \colon D \to E$ with
\begin{gather}
\| \widehat{\theta} - \theta\| \leq \delta, \label{eq:cutoff-norm}\\
1 - \widehat{\theta} (1)
= \frac{(1 - \theta (1) - \delta)_+}{1 - \delta}.\label{eq:cutoff-defect}
\end{gather}
Also, for $b \in E$ and $x \in D$, we have
\begin{equation}
\|[\widehat{\theta} (x), b]\|
 \leq \|[\theta (x), b]\| + 2\delta \|b\| \|x\|.
 \label{eq:cutoff-central}
\end{equation}
\end{lem}

\begin{proof}
Equations \eqref{eq:cutoff-norm} and \eqref{eq:cutoff-defect}
are exactly Lemma 4.17 of the combined manuscript in \cite{mp1}, 
with $\psi_0=\theta$ and $\ep=\delta\in(0,1)$. The additional estimate 
needed here follows from
\[
\|[(\widehat\theta-\theta)(x),b]\|
\leq 2 \| b\| \|(\widehat{\theta}-\theta)(x)\|
 \leq 2\delta \|b\| \|x\|.
\]
Adding $\|[\theta(x),b]\|$ implies \eqref{eq:cutoff-central}.
\end{proof}

\begin{prp}\label{prop:quotient-to-tracial}
Let $A$ be a simple separable unital infinite dimensional stably finite C*-algebra. 
If there is a unital homomorphism $\rho \colon \mathcal{Z} 
\to (A_\infty / J) \cap A'$, then $A$ is tracially $\mathcal{Z}$-stable.
\end{prp}

\begin{proof}
By using Lemma \ref{lem:central-lift} and Lemma \ref{lem:Theta},
we  obtain $h\in J_+$, $t=1-h$, and $\Theta \colon A \otimes 
\mathcal{Z} \to A_\infty$. Let $F\subseteq A$ be a finite set, 
$\varepsilon>0$, $a \in A_+ \setminus \{0\}$, and $n \in \mathbb{N}$. 
By Lemma~2.4 of \cite{PhiLarsub}, there are 
orthogonal nonzero positive elements $a_0, a_1\in \overline{a A a}$.
We have $(A \otimes \mathcal{Z}) \otimes \mathcal{Z} 
\cong A \otimes \mathcal{Z}$ and so by using Proposition 2.2 of \cite{ho}, 
it is tracially $\mathcal{Z}$-stable. Therefore, there is a cpc order 
zero map $\psi \colon M_n \to A\otimes \mathcal{Z}$, such that for 
$b\in F$ and $x \in M_n$ with $\|x\| \leq 1$, we have
\begin{gather}
 1-\psi(1)\precsim_{A\otimes \mathcal{Z}}a_0 
 \otimes 1,\label{eq:psi-defect}\\
\|[\psi(x),b\otimes1]\| <\frac{\varepsilon}{8}.
\label{eq:psi-central}
\end{gather}
Set $\theta=\Theta\psi$, which is a cpc order zero map.
By using identities in Lemma \ref{lem:Theta}, for $b \in F$ and $x \in M_n$ with
 $\|x\| \leq 1$ we have
\begin{equation}
\|[\theta(x),b]\|< \frac{\varepsilon}{8}.
\label{eq:theta-central}
\end{equation}

Since $\Theta(1) = t = 1 - h$, by using Lemma  \ref{lem:Jideal} and applying
Lemma \ref{lem:ozCu} to \eqref{eq:psi-defect} in the second line,
commutation of $t$ with $A$, and $0\leq ta_0 \leq a_0$ in the fourth 
line, we have
\begin{align}
 1 - \theta (1) = h + \Theta(1 - \psi (1))
 &\precsim_B h\oplus\Theta (1 - \psi (1))\notag\\
 &\precsim_B a_1\oplus\Theta (a_0 \otimes 1)\notag\\
 &=a_1\oplus ta_0\notag\\
 &\precsim_B a_1\oplus a_0
 \sim_{A_\infty} a_1 + a_0
 \precsim_{A_\infty} a. \label{eq:defect-in-B}
\end{align}

By Lemma~\ref{lem:matrixlift}, there are cpc order zero lifts
$\theta_m \colon M_n \to A$ of $\theta$.
Set $M = \max(\{1\}\cup\{\| b\| \colon b \in F\})$ and
\begin{equation}
 0<\delta<\min\{\frac{1}{2}, \frac{\varepsilon}{8M}\}.
 \label{eq:delta-choice}
\end{equation}
By using \eqref{eq:defect-in-B}, there is 
$N_1 \in \mathbb{N}$ such that for all $m \geq N_1$, we have
\begin{equation}  \label{eq:coordinate-defect}
 (1-\theta_m(1)-\delta)_+\precsim_A a. 
\end{equation}
By Lemma~\ref{lem:uniform} and \eqref{eq:theta-central}, there is 
$N_2 \in \mathbb{N}$ such that for all $m \geq N_2$, for $b \in F$,
we have
\begin{equation}  \label{eq:coordinate-central}
 \sup_{\| x\| \leq 1} \|[\theta_m (x), b]\| < \frac{\varepsilon}{2}.
\end{equation}

Choose $m \geq \max \{N_1, N_2\}$ satisfying both
\eqref{eq:coordinate-defect} and \eqref{eq:coordinate-central},
and apply Lemma~\ref{lem:cutoff} to $\theta_m$ and 
$\delta$. We obtain a cpc order zero map $\widehat{\theta} \colon M_n \to A$
such that
\[
1 - \widehat{\theta} (1)
= \frac{(1 - \theta_m (1) - \delta)_+}{1 - \delta}
 \precsim_A a.
\]
For $b\in F$ and $x \in M_n$ with $\|x\| \leq 1$, we have
\[
\|[\widehat{\theta} (x), b]\|
< \frac{\varepsilon}{2} + 2 M \delta
 < \frac{3 \varepsilon}{4}<\varepsilon.
\]
This is Definition \ref{def:tZA}.
\end{proof}

\begin{prp}\label{prop:tracial-to-quotient}
Let $A$ be a simple separable unital infinite dimensional stably
finite C*-algebra. If $A$ is tracially $\mathcal{Z}$-stable,
then there is a unital injective $*$-homomorphism
$\rho \colon \mathcal{Z} \to (A_\infty / J) \cap A'$. 
\end{prp}

\begin{proof}
Let $(c_m)_{m \in \mathbb{N}}$ be given by Lemma \ref{lem:coinitial}. 
Therefore, we have $c_m \in A_+ \setminus\{0\}$ with $\|c_m\| = 1$,
such that for all $a \in A_+ \setminus\{0\}$, there is $N (a) \in \mathbb{N}$ 
such that for all $m \geq N(a)$, we have $c_m\precsim_A a$.
Choose a dense sequence $(a_j)_{j \geq 1}$ in the closed unit ball
of $A$, and set $F_m=\{1_A, a_1, \ldots, a_m\}$.
For each $m \geq 1$, apply Definition \ref{def:tZA}
with $F_m$, $\frac{1}{m}$, and $c_m$.
Therefore, for each $m \geq 1$, we obtain a cpc order zero map
$\varphi_m \colon M_{2^m} \to A$ satisfying
\begin{equation}\label{eq:dm}
1_A - \varphi_m (1_{2^m}) \precsim_A c_m
\end{equation}
and for $a\in F_m$ and $x \in M_{2^m}$ with $\|x\| \leq 1$
\begin{equation}\label{eq:comm}
\|[\varphi_m(x),a]\| < \frac{1}{m}.
\end{equation}
Set $e_m = \varphi_m (1_{2^m})$, $e = [(\varphi_m(1_{2^m}))_m]$,
and $[(1_A - e_{m})_m] = 1_{A_\infty} - e$.

Let $\varepsilon>0$ and $a \in A_+ \setminus \{0\}$.
By using Lemma \ref{lem:coinitial}, there is $m_0$ such that
$c_m\precsim_A a$ for all $m \geq m_0$. We have 
\[
(1_A - \varphi_m (1_{2^m}) - \varepsilon)_+ 
\precsim_A (1_A - \varphi_m (1_{2^m})) \precsim_A c_m \precsim_A a.
\]
Now, by using  Lemma \ref{lem:Jideal}, we have
\begin{equation}\label{eq:dJ}
 [(1_A - \varphi_m (1_{2^m}))_m] \in J 
\quad \mbox{and} \quad  q (e) = q (1_B - [(1_A - \varphi_m (1_{2^m}))_m])
= 1_{A_\infty / J}.
\end{equation}

For $m \geq r$, define the unital embedding
$\iota_{r, m}\colon M_{2^r} \to M_{2^m}$ given by
$\iota_{r, m} (x) = x \otimes 1_{2^{m - r}}$, where 
 $\iota_{r,r}=\id$. Define
\[
\psi_{r, m} (x) =
\begin{cases}
0, & m < r,\\
\varphi_m (\iota_{r, m} (x)), & m \geq r.
\end{cases}
\]
We have 
$\sup_m \|\psi_{r, m} (x)\| \leq \|x\|$ and so the map
$\widetilde{\Psi}_r \colon M_{2^r} \to \ell^\infty(\mathbb{N}, A)$,
given by $\widetilde{\Psi}_r (x) = (\psi_{r, m} (x))_{m \geq 1}$,
is well defined and cpc order zero.
Therefore
\begin{equation}\label{eq:Psi}
\Psi_r = \pi_\infty \circ \widetilde{\Psi}_r \colon M_{2^r} \to A_\infty 
\end{equation}
is a cpc order zero map.

We want to show that $\Psi_{r} (M_{2^r}) \subseteq A_\infty \cap A'$.
Fix $r$ and let $x\in M_{2^r}$ with $\|x\|\leq 1$, and $a$ in the 
closed unit ball of $A$. For every $k > 1$, there is $j$ with $\|a - a_j\| < \frac{1}{k}$.
For $m \geq \max\{r, j\}$, by using \eqref{eq:comm}, we have
\begin{align}\label{eq:densecentral}
\|[\psi_{r, m}(x), a]\|
& \leq \|[\psi_{r, m} (x), a_j]\|
+ 2 \|\psi_{r, m} (x)\| \| a - a_j\| \notag\\
& \leq \frac{\|x\|}{m} + \frac{2 \|x\|}{k}.
\end{align}
Therefore, it follows that for every $a\in A$, we have 
$\limsup_{m \to \infty} \|[\psi_{r, m} (x), a]\| = 0$.
In particular, $q \circ \Psi_r$ takes values in $(A_\infty / J) \cap A'$.

For $m \geq r$, we have $\psi_{r,m}(1_{2^r}) = \varphi_m(1_{2^m})$.
The sequences $(\psi_{r, m}(1_{2^r}))_m$ and
$(\varphi_m(1_{2^m}))_m$ differ only in their first $r - 1$
coordinates. Their difference lies in $c_0 (\mathbb{N}, A)$. Hence,
$\Psi_r (1_{2^r}) = e$.
Set $\sigma_r = q \circ \Psi_r \colon M_{2^r} \to (A_\infty / J) \cap A'$.
It is a cpc order zero map and \eqref{eq:dJ} implies unitality,
$ \sigma_r (1_{2^r}) = q (e) = 1_{A_{\infty} / J}$, so $\sigma_r$ is a
$*$-homomorphism. 

Now, by considering the map $\iota_r \colon M_{2^r} \to M_{2^{r+1}}$, 
given by $\iota_r(x)=x\otimes1_2$, for $m \geq r + 1$, we have 
\[
\psi_{r + 1, m}(\iota_r (x))
= \varphi_m (\iota_{r + 1, m}(\iota_r (x)))
= \varphi_m (\iota_{r, m}(x))
= \psi_{r, m} (x).
\]
For $m<r$, both coordinates are zero. Only the coordinate $m=r$
can differ. That difference vanishes under $\pi_\infty$. Therefore, we have
\begin{equation}\label{eq:compatibility}
 \Psi_{r + 1} \circ \iota_r = \Psi_r \ \mbox{and} \
 \sigma_{r + 1} \circ \iota_r = \sigma_r.
\end{equation}
This is compatibility in the sequence algebra and in its
quotient.

Now, identify the matrix algebras as the nested unital stages
$ U_1\subset U_2\subset\cdots\subset U$, $U_r\cong M_{2^r}$, and 
$U=\overline{\bigcup_rU_r}=M_{2^\infty}$.

Define $\sigma_0$ on the algebraic union by
$\sigma_0(x)=\sigma_r(x)$ when $x\in U_r$.
Equation \eqref{eq:compatibility} makes this well defined.
For any two elements of the union, choose one stage containing
both, the homomorphism properties at that stage show that
$\sigma_0$ is linear, multiplicative, and adjoint preserving.
Each $\sigma_r$ is injective and therefore isometric, so
$\|\sigma_0 (x)\| = \|x\|$, when $x \in \bigcup_r U_r$.
It follows that $\sigma_0$ extends uniquely to an isometric
linear map $\sigma \colon U \to (A_\infty / J) \cap A'$. Also, 
$\sigma$ is a $*$-homomorphism. The stages have a common unit, 
and $\sigma_0 (1_U) = 1_{A_\infty / J}$, hence $\sigma$ is unital and injective.

Finally, since $U \otimes \mathcal{Z} \cong U$, take a unital embedding
$\kappa \colon \mathcal{Z} \to U$. Then
\[
\rho = \sigma \circ \kappa \colon \mathcal{Z} \to A_\infty / J \cap A'
\]
is a unital injective $*$-homomorphism.
\end{proof}

\begin{thm} \label{thm:tracially-Z-abs} 
Let $A$ be a simple separable unital infinite dimensional stably 
finite C*-algebra. Let $G$ be a second countable compact group.  
Let $\alpha \colon G \to \mathrm{Aut}(A)$ be an action which 
has the tracial Rokhlin property with comparison and such that 
$\alpha_g$ is strongly tracially approximately inner for some 
nontrivial $g \in G$. Then $A$ is tracially $\mathcal{Z}$-stable.
\end{thm}

\begin{proof}
Consider the ideal $J \triangleleft A_\infty$ and the quotient $A_\infty / J$.
Theorem \ref{prop:centralZ} provides a unital homomorphism
$\mathcal{Z} \to (A_\infty / J) \cap A'$. Proposition \ref{prop:quotient-to-tracial}
implies the tracial $\mathcal{Z}$-stability.
\end{proof}

\section{Nearly tracially approximately inner automorphisms and 
tracial \texorpdfstring{$\mathcal{Z}$}{Z}-stability of the crossed products} 
\label{NTRAppInn}

In this section, we introduce the tracial analog of nearly approximate
innerness defined in \cite{hirsh}. Our definition is the combination of 
nearly approximate innerness and tracially approximate innerness defined in 
\cite{phillips}.

We recall two main definitions that are from \cite{hirsh} 
and \cite{phillips}, respectively.

\begin{dfn} [Definition 4.1 of \cite{hirsh}] \label{def:nai}
Let $A$ be a unital C*-algebra and let $\alpha \in \mathrm{Aut}(A)$. 
We say that $\alpha$ is \emph{nearly approximately inner} if 
there exists a dense subset $A_0$ of the unit ball of $A$ and 
a sequence $n_\ell \to \infty$ of positive integers such that for 
any $\varepsilon>0$ and any finite $F \subset A_0$ there exists 
$\ell_0 \in \mathbb{N}$ such that for all $\ell \geq \ell_0$, 
there exists $v_\ell \in U (A)$ such that 
$\|v_\ell a v_{\ell}^*  - \alpha^{n_\ell} (a)\| < \varepsilon$ 
for all $a \in \alpha^{k}(F)$, for $k \in \{-7 n_\ell, -7 n_\ell +1, \ldots , 7 n_\ell \}$.
\end{dfn}

\begin{dfn} [Definition 5.1 of \cite{phillips}]\label{def:tai}
Let $A$ be a simple separable unital infinite dimensional C*-algebra
and let $\alpha \in \mathrm{Aut} (A).$ We say that $\alpha$ is
{\emph{tracially approximately inner}} if for every finite set
$F \subseteq A,$ every $\varepsilon > 0,$
and every positive element $x \in A$ with $\| x \| = 1,$
there exist $p_1, p_2, v \in A$
such that:
\begin{enumerate}
\item 
$p_1$ and $p_2$ are projections, $v^* v = p_1,$ and $v v^* = \alpha (p_2)$.
\item 
$\| p_1 a - a p_1 \| < \varepsilon$ and $\| p_2 a - a p_2 \| < \varepsilon$
for all $a \in F$.
\item 
$\| v p_1 a p_1 v^* - \alpha (p_2 a p_2) \| < \varepsilon$ for all $a \in F$.
\item 
$1 - p_1$ and $1 - p_2$ are Murray-von Neumann equivalent
to projections in ${\overline{x A x}}.$
\item
$\| p_1 x p_1 \| > 1 - \varepsilon$ and $\| p_2 x p_2 \| > 1 - \varepsilon$.,
\end{enumerate}
\end{dfn}

In the following definition, we denote unit ball of C*-algebra $A$, with $A_1$.
\begin{dfn}\label{def:ntai}
Let $A$ be a simple separable unital infinite dimensional C*-algebra
and $\alpha \in \Aut(A)$. We say that $\alpha$ is \emph{nearly tracially
approximately inner} if there is a sequence of positive integers
$n_\ell \to \infty$ such that for every finite set $F \subseteq A_1$, every
$\varepsilon>0$, and every $x \in A_+$ with $\|x\|= 1$, 
there is $\ell_0$ such that for every $\ell \geq \ell_0$, there 
are projections $p_1, p_2 \in A$ and a partial isometry $v \in A$ such that
\begin{enumerate}
\item 
$v^* v = p_1$ and $v v^* = \alpha^{n_\ell} (p_2)$.
\item 
$\|p_i a - a p_i\| < \varepsilon$ for all $a \in 
\bigcup_{|k| \leq 7n_\ell} \alpha^k (F)$
and $i= 1, 2$.
\item 
$\|v p_1 a p_1 v^* - \alpha^{n_\ell} (p_ 2 a p_2)\| 
< \varepsilon$ for all
$a \in \bigcup_{|k| \leq 7 n_\ell} \alpha^k (F)$.
\item 
$1 - p_i \precsim_A x$ for $i = 1,2$.
\item 
$\|p_i x p_i\| > 1 - \varepsilon$ for $i = 1, 2$.
\end{enumerate}
\end{dfn}

The factor $7$ follows Hirshberg's convention in \cite{hirsh}. 
The author explicitly notes its technical origin immediately after 
Definition 4.1 of \cite{hirsh}. One may define variants using 
any fixed $C>0$ and $|k|\leq\lfloor Cn_\ell\rfloor$.
A larger $C$ implies a smaller $C$ by restriction. We follow 
the original definition of nearly approximate innerness and we do not try 
to optimize the number $7$.

In the following, we show that nearly tracially approximately innerness is 
weaker than tracially approximate innerness and nearly approximately innerness.

\begin{prp}\label{prop:implications}
Let $A$ be a simple separable unital infinite dimensional C*-algebra
and $\alpha \in \mathrm{Aut}(A)$. The following statements hold.
\begin{enumerate}
\item \label{alphamtontai}
If $\alpha^m$ is tracially approximately inner for some integer
$m \geq 1$, then $\alpha$ is nearly tracially approximately inner.
\item \label{naitontai}
If $\alpha$ is nearly approximately inner, then it is nearly
tracially approximately inner.
\end{enumerate}
\end{prp}

\begin{proof}
For \eqref{alphamtontai}, tracially approximately inner automorphisms are
closed under composition by Proposition 5.7 of \cite{phillips}. Now, set $n_\ell = m \ell$.
Thus $\alpha^{m\ell}$ is tracially approximately inner for each $\ell$.
For any fixed $F$, $\varepsilon$, and $x$ as in Definition \ref{def:ntai}, apply 
tracial approximate innerness of $\alpha^{m\ell}$ to the finite set
$\bigcup_{|k| \leq 7 m \ell} \alpha^k (F)$. For \eqref{naitontai}, use 
the unitary from Definition \ref{def:nai} and take $p_1 = p_2 = 1$. 
All five requirements of Definition \ref{def:ntai} hold.
\end{proof}

\begin{dfn}[Definition 1.1 of \cite{osph}]\label{TRPDfn}
Let $A$ be a simple unital infinite dimensional stably finite C*-algebra  
and let $\alpha \in \mathrm{Aut} (A).$ We say that $\alpha$ has the 
{\emph{tracial Rokhlin property}} if for every finite set $F \subset A,$ 
every $\varepsilon > 0,$ every $n \in \mathbb{N},$ and every 
$x \in A_+ \setminus \{0\}$, there are mutually orthogonal projections
$e_0, e_1, \ldots, e_n \in A$ such that:
\begin{enumerate}
\item
$\| \alpha (e_j) - e_{j + 1} \| < \varepsilon$ for $0 \leq j \leq n - 1.$
\item
$\| e_j a - a e_j \| < \varepsilon$ for $0 \leq j \leq n$ and all $a \in F.$
\item
With $e = \sum_{j = 0}^{n} e_j,$ the projection $1 - e$ is 
Murray-von Neumann equivalent to a projection in $\overline{x A x}$.
\end{enumerate}
\end{dfn}

The following lemma is the explanation after Definition 2.10 of \cite{hirsh}, 
we bring it here as a lemma just for convenience.
\begin{lem}\label{lem:intertwine}
Let $A$ be a simple separable unital infinite dimensional C*-algebra,
$\gamma \in \mathrm{Aut} (A)$, a finite subset $E \subseteq A_1$, 
$\delta>0$, and $x \in A_+$ with $\|x\| = 1$. If $\gamma$ is tracially 
approximately inner, then there is a partial isomerty $v \in A$ such 
that for all $a \in E$ \begin{equation}\label{eq:intertwine}
\| v a - \gamma (a) v\| < 3 \delta.
\end{equation}
\end{lem}

\begin{proof}
Apply Definition \ref{def:tai} to $E \subseteq A_1$, 
$\delta>0$, and $x \in A_+$ of the statement. We obtain projections 
$p_1, p_2 \in A$ and a partial isometry $v \in A$ that satisfy conditions (1)-(5)
of Definition \ref{def:tai}. By using $v = v p_1 = \gamma (p_2) v$, we have the 
following
\[
v a - \gamma (a) v
= v p_1 a (1 - p_1) + \bigl(v p_1 a p_1 v^* - \gamma (p_2 a p_2)\bigr) v
+ \bigl(\gamma(p_2 a p_2) v - \gamma (a) v \bigr),
\]
which yields \eqref{eq:intertwine}.
\end{proof}

\begin{lem} \label{lem:density}
Let $A$ be a separable unital C*-algebra, let $(F_j)_{j \geq 1} 
\subseteq A_1$ be increasing finite sets with dense union in $A_1$, and let 
$(\gamma_j)_{j \geq 1} \in \mathrm{Aut} (A)$. 
Let $t_j, q_j\in A$ be contractions and let $\varepsilon_j>0$ be 
such that $\lim_{j \to \infty} \varepsilon_j = 0$. Suppose that for 
every $f \in F_j$,
\[
\|t_j f - \gamma_j (f) t_j \| \leq \varepsilon_j \quad
\mbox{and} \qquad \| q_j f - f q_j \| \leq \varepsilon_j.
\]
Then for every $a \in A$,
\[
\lim_{j \to \infty}\|t_j a - \gamma_j (a) t_j \| = 0 \quad
\mbox{and} \qquad  \lim_{j \to \infty} \| q_j a - a q_j\| = 0.
\]
\end{lem}

\begin{proof}
First, let $a \in A_1$. There are $n, m \in \mathbb{N}$ and $f \in F_m$ such that
$\| a - f \|< \frac{1}{n}$. For $j \geq m$, we have
\begin{align*}
\| t_j a - \gamma_j (a) t_j\|
 &\leq 2 \| a - f\| + \| t_j f - \gamma_j (f) t_j\|
< \frac{2}{n} + \varepsilon_j \\
\| q_j a - a q_j\| & \leq 2 \| a - f\| + \| q_j f - f q_j\|
<  \frac{2}{n} + \varepsilon_j.
\end{align*}
Take the limit superior as $j \to \infty$ and then let $n \to \infty$.
For arbitrary $a \in A$, apply this to $\frac{a}{\max\{1,\|a\|\}}$.
\end{proof}

\begin{lem} \label{lem:lift}
Let $A$ be a unital C*-algebra and let $a \in A_+ \setminus \{0\}$.
Suppose $\varphi \colon M_2 \to A_\infty \cap A'$ is a possibly nonunital
$*$-homomorphism. Let $[(d_j)_{j \geq 1}] = 
1_{A_\infty}-\varphi(1_{M_2})$ such that $d_j \precsim_A a$ for every $j \geq 1$.
Then, for every finite set $F \subseteq A$ and $\varepsilon>0$, there is a
possibly nonunital $*$-homomorphism $\psi \colon M_2 \to A$ such that
for all $b \in F$
\begin{enumerate}
\item \label{Cutnz}
$1_A - \psi (1_{M_2}) \precsim_A a$.
\item \label{commap}
$\sup_{z \in (M_2)_1} \|\psi (z) b - b \psi (z) \| < \varepsilon$.
\end{enumerate}
\end{lem}

\begin{proof}
Let $F$ and $\varepsilon$ be given as in the statement. 
For $N \geq 1$, define
\begin{equation}\label{eq:finite-support-ideal}
 J_N = \{(x_1, \ldots, x_N, 0, 0, \ldots) \colon  x_1, \ldots, x_N \in A\}.
\end{equation}
It can be seen that $(x_j)_{j \geq 1}\mapsto (x_j)_{j > N}$ is a surjective 
$*$-homomorphism with kernel $J_N$. Therefore, $J_N$ is a closed 
two-sided ideal and 
\begin{equation}\label{eq:tail-product}
\ell^\infty(\mathbb{N}, A) /J_N \cong \ell^\infty(\{N + 1, N + 2,\ldots\}, A).
\end{equation}
The ideals are increasing and contained in $c_0 (\mathbb{N}, A)$. 
For $x = (x_j) \in c_0 (\mathbb{N}, A)$, the element $x^{(N)} =
(x_1, \ldots, x_N, 0, 0, \ldots)$ belongs to $J_N$, and
\[
\|x - x^{(N)}\| =\sup_{j > N}\|x_j\| \to 0.
\]
It follows that $\overline{\bigcup_NJ_N} = J$. The inclusion $J_N \subset J$
induces the quotient homomorphism $\pi_N \colon \ell^\infty(\mathbb{N}, A) /J_N 
\to \ell^\infty(\mathbb{N}, A)/J$, given by $\pi_N(x + J_N) = x + J$. 

The element $P = \varphi (1_{M_2})$ is a projection and satisfies
$P \varphi (z) = \varphi (z) P = \varphi (z)$ for every $z \in M_2$, and
the same is true also for $1 - P$. Therefore, a map 
$\widetilde{\varphi}\colon M_2 \oplus \mathbb{C} \to A_\infty$,
given by $\widetilde{\varphi} (z, \lambda) = \varphi (z) + \lambda (1 - P)$,
is a unital $*$-homomorphism. In fact, it sends $(1_{M_2},1)$ to $1_{A_\infty}$.
By equivariant semiprojectivity, Definition 1.1 and Theorem 2.6
of \cite{Semi}, applied with the trivial group and the ideals $J_N$, there
are $N$ and a unital $*$-homomorphism $\Psi \colon M_2 \oplus \mathbb{C} \to 
\ell^\infty(\mathbb{N}, A)/J_N$ satisfying
$\pi_N \Psi = \widetilde{\varphi}$.

The isomorphism in \eqref{eq:tail-product} is given by
\[
\kappa_N \colon \ell^\infty(\mathbb{N}, A) / J_N \to
T_N :=\ell^\infty(\{N + 1, N + 2, \ldots\}, A),
\]
with $\kappa_N ((x_j)_j + J_N) = (x_j)_{j > N}$. For each $j > N$, 
evaluation at the $j$th coordinate is the unital $*$-homomorphism
$\mathrm{ev}_j \colon T_N \to A$ given by $\mathrm{ev}_j ((x_k)_{k > N}) 
= x_j$.
Therefore
\[
\Psi_j = \mathrm{ev}_j \circ \kappa_N \circ \Psi \colon
M_2 \oplus \mathbb{C} \to A
\]
is a unital $*$-homomorphism. Restricting to $M_2 \oplus 0$ yields a 
$*$-homomorphism. In fact, it can be obtained by composing with the 
inclusion $\iota \colon M_2\to M_2 \oplus \mathbb{C}$,
$\iota (z) = (z, 0)$. In other words, for $z \in M_2$ and $j > N$ 
define
\[
\psi_j (z) = \Psi_j (z, 0)
= \mathrm{ev}_j \bigl(\kappa_N (\Psi (z, 0))\bigr).
\]
This map is linear, and for $z, w \in M_2$ it satisfies
\begin{align*}
\psi_j (z w)
& = \Psi_j ((z, 0)(w, 0)) = \Psi_j(z, 0) \Psi_j(w, 0)
=\psi_j (z) \psi_j (w),\\
\psi_j (z^*) & = \Psi_j ((z, 0)^*) = \Psi_j (z, 0)^* = \psi_j (z)^*,
\end{align*}
which proves that $\psi_j$ is a $*$-homomorphism.
Set $\psi_j = 0$ for $j \leq N$. By definition of $\pi_N$ and
$\pi_N \Psi = \widetilde{\varphi}$, for $z\in M_2$, we have
\[
q ((\psi_j (z))_j) = \pi_N (\Psi (z, 0))
=\widetilde{\varphi} (z, 0) = \varphi (z).
\]

Each $e_j = 1_A - \psi_j (1_{M_2})$ is a projection.
The elements $(e_j)$ and $(d_j)$ have the same quotient class, so
\begin{equation}\label{eq:liftcomp}
\| e_j - d_j\| \to 0,
\end{equation}
as $j \to\infty$. Therefore, there is $j_0$ such that for all $j > j_0$, we have  
$\| e_j - d_j\| < \frac{1}{2}$.
By using Lemma~1.4(3) and~(10) of \cite{PhiLarsub}, we have
\[
1_A - \psi_j (1_{M_2}) = e_j \sim_A \frac{1}{2} e_j = (e_j - \frac{1}{2})_+
\precsim_A d_j \precsim_A a.
\]
Now, fix $b \in F$ and let
$(E_{k l})_{1 \leq k, l \leq 2}$ be the standard matrix units of $M_2$.
Since $q$ is a $*$-homomorphism, $q((\psi_j(E_{kl}))_j)=\varphi(E_{kl})$,
and $\varphi (M_2)\subseteq A_\infty \cap A'$, we have
\[
q (([\psi_j (E_{kl}), b])_j) = [\varphi (E_{kl}), b] = 0,
\]
which for $1 \leq k, l \leq 2$, yields $\|[\psi_j (E_{kl}), b]\| \to 0$
as $j \to \infty$. Let $m_j (b) = \max_{1 \leq k, l \leq2}\|[\psi_j (E_{k l}), b]\|$,
which tends to zero as $j \to \infty$.

Now, let $z = \sum_{k, l =1}^2 z_{k l}E_{k l} \in M_2$ and $b \in F$.
We have
\begin{align*}
\| \psi_j (z) b - b \psi_j (z)\|
& \leq \sum_{k,l=1}^2|z_{kl}| \| \psi_j (E_{k l}) b - b \psi_j (E_{k l})\|  \\
& \leq \| z \| \sum_{k, l = 1}^2 \| \psi_j (E_{k l}) b - b \psi_j (E_{k l})\| \\
& \leq 4 \| z \| m_j (b),
\end{align*}
which yields 
\begin{equation}\label{eq:uniform}
\sup_{z \in (M_2)_1} \| \psi_j (z) b - b \psi_j (z)\|
\leq 4 m_j(b) = 4 \max_{1 \leq k, l \leq2}
\| \psi_j (E_{k l}) b - b \psi_j (E_{k l})\| \to 0,
\end{equation}
as $j \to \infty$. Therefore, there is $j_{0 0} \in \mathbb{N}$ such that 
for all $j > j_{0 0}$, we have $\sup_{z \in (M_2)_1} \| \psi_j (z) b - b 
\psi_j (z)\| < \varepsilon$. Now, choose $j \in \mathbb{N}$ large enough 
such that $j > \max \{j_0, j_{0 0}\}$ and fix that. Set $\psi = \psi_j$, which 
satisfies conditions \eqref{Cutnz} and \eqref{commap}. 
\end{proof}

\begin{thm}\label{prop:A}
Let $A$ be a simple separable unital infinite dimensional stably finite
C*-algebra. If $\alpha \in \mathrm{Aut}(A)$ is tracially approximately 
inner and has the tracial Rokhlin property, then $A$ is tracially 
$\mathcal{Z}$-stable.
\end{thm}

\begin{proof}
Let $x \in A_+ \setminus \{0\}$. By using Lemma 2.4 and Lemma 2.6 
of \cite{PhiLarsub}, choose $c, d \in A_+$ with
$\|c\| = \|d\| = 1$ such that 
\begin{equation}\label{eq:fivec}
5 \langle c\rangle \leq \langle x\rangle,\qquad d \precsim_A c,\qquad 
\mbox{and} \quad d \precsim_A\alpha^{-1}(c).
\end{equation}
Thus $\alpha (d)\precsim_A c$ as well. Let $(F_j)_j \subseteq A_1$ be
increasing finite subsets with dense union and set $\delta_j = \frac{1}{j + 1}$.
By applying Definition \ref{def:tai}, to $F_j$, $\delta_j$, and $c$, we 
obtain projections $p_{1, j}, p_{2,j}$ and partial isomerty $v_j$ in $A$ 
such that
\begin{enumerate}[label=(\arabic*),ref=\arabic*,series=tai-proof]
\item
 $v_j^* v_j = p_{1, j}$ and  $v_j v_j^* = \alpha (p_{2, j})$
\item
$1 - p_{i, j} \precsim_A c$.
\end{enumerate}
Now, by applying the tracial Rokhlin property, Definition \ref{TRPDfn}, 
of $\alpha$ to $F_j \cup\{p_{1, j},p_{2,j},v_j,v_j^*\}$, $\delta_j$, and 
$c$, with $n =1$, we obtain mutually orthogonal projections 
$e_{0,j},e_{1,j}$ in $A$ such that 
\begin{enumerate}[resume=tai-proof]
\item \label{shift}
$\| \alpha (e_{0, j}) - e_{1, j}\| < \delta_j$.
\item \label{commute}
$\|e_{i, j} a - a  e_{i, j}\| < \delta_j$, for all $a \in F_j \cup\{p_{1, j},p_{2,j},v_j,v_j^*\}$
and $i = 0, 1$.
\item
$1 - e_{0, j} - e_{1, j} \precsim_A c$.
\end{enumerate}

Again, by applying tracial approximate innerness of $\alpha$ to 
\[
S_j :=F_j\cup\{p_{2,j},e_{0,j}\}
\cup\alpha^{-1}\big(\{p_{1,j},e_{1,j},v_j,v_j^*\}\big),
\]
$\delta_j$, and $d$, we obtain projections $q_{1, j}, q_{2, j}$ and a partial isometry
$w_j$ in $A$  such that 
\begin{enumerate}[resume=tai-proof]
\item
$w_j^* w_j = q_{1,j}$ and  $w_j w_j^* = \alpha (q_{2, j})$.
\item \label{q-com}
$\| q_{1, j} a - a q_{1, j}\| < \delta_j$ and 
$\| q_{2, j} a - a q_{2, j} \| < \delta_j$ for all $a \in S_j$.
\item
$1 - q_{i, j}\precsim_A d$.
\end{enumerate}
Now, define the following elements of $A_\infty$:
\[
\begin{aligned}
p_s & =\pi_\infty ((p_{s, j})_{j \geq 1}),&
q_s & =\pi_\infty ((q_{s, j})_{j \geq 1}) &&(s = 1, 2),\\
e_i & =\pi_\infty ((e_{i, j})_{j \geq 1}) &&&&(i = 0, 1),\\
v & = \pi_\infty ((v_j)_{j \geq 1}),&
w &=\pi_\infty ((w_j)_{j \geq 1}).
\end{aligned}
\]

Since $\pi_\infty$ is a $*$-homomorphism, $p_s$, $q_s$, and $e_i$ are projections,
we have
\[
v^*v=p_1,\quad vv^*=\beta_\infty(p_2),\quad
w^*w=q_1,\quad \mbox{and} \quad ww^*=\beta_\infty(q_2).
\]
By using Lemma \ref{lem:density}, it can be seen that 
$p_s,q_s,e_i\in A_\infty\cap A'$. Also, since for every $b \in A$,
\[
\lim_{j \to \infty} \|\alpha (q_{2, j}) b - b \alpha (q_{2, j})\| = \lim_{j \to \infty}
\| q_{2, j} \alpha^{-1}(b) - \alpha^{-1}(b) q_{2, j}\|= 0,
\]
we have $\alpha_\infty (q_2) \in A_\infty \cap A'$.

By using Lemma \ref{lem:intertwine}, for every $f \in F_j$, we know that 
$\|v_j f - \alpha (f) v_j\| < 3\delta_j$ and $\|w_j f - \alpha (f) w_j\| < 3\delta_j$.
Now, Lemma \ref{lem:density} extends their convergence
to zero to every $b \in A$. By applying $\pi_\infty$, for $b\in A$, we have
\begin{equation}\label{eq:twoint}
v b = \alpha (b) v \quad \mbox{and} \quad w b = \alpha (b) w.
\end{equation}

Now, by using mutual orthogonality of projections $e_{i, j}$, \eqref{shift}, 
and \eqref{commute}, for $i = 0, 1$ and $s = 1, 2$, we have the following
\begin{enumerate}[resume=tai-proof]
\item \label{eq:etower}
$e_0 e_1 = 0$.
\item
$\alpha_\infty (e_0) = e_1$.
\item
$e_i p_s = p_s e_i$.
\item
$e_i v = v e_i$.
\end{enumerate}

Now, for $x_j\in\{p_{1,j},e_{1,j},v_j\}$, by using \eqref{q-com}, we have
\[
\|[\alpha (q_{2, j}), x_j]\|
= \|\alpha ([q_{2, j}, \alpha^{-1}(x_j)])\|<\delta_j.
\]

Using $\pi_\infty$ yields
\begin{enumerate}[resume=tai-proof]
\item
$ [q_1, p_2] = [q_1, e_0] = 0$.
\item \label{eq:qcomm}
$[\alpha_\infty (q_2), p_1] = [\alpha_\infty (q_2), e_1]
=[\alpha_\infty (q_2), v]=0$.
\end{enumerate}

Finally, by applying Lemma \ref{lem:intertwine} to $p_{2, j}, e_{0, j} \in S_j$, 
we have
\[
\|w_j p_{2, j} - \alpha (p_{2, j}) w_j\| < 3 \delta_j \quad \mbox{and} \quad
\|w_j e_{0, j} - \alpha (e_{0, j}) w_j\| < 3 \delta_j.
\]

Also, we have 
\begin{equation}\label{eq:wvar}
w p_2 = \alpha_\infty (p_2) w \quad \mbox{and} \quad 
w e_0 = \alpha_\infty (e_0) w = e_1 w.
\end{equation}

Define
\[
r_0 = e_0 p_2 q_1,\quad r_1 = e_1 p_1 \alpha_\infty (q_2),\quad
\mbox{and} \quad z = e_1 v^* w e_0.
\]

Every pair of factors in either $r_i$ commutes by
\eqref{eq:etower}--\eqref{eq:qcomm}, so $r_i$ is a projection.
Also, they are orthogonal. We compute as follows: 
\begin{align}
z^* z
& = e_0 w^* v e_1 v^* w e_0 \notag \\
& = e_0 w^* e_1 \beta_\infty (p_2) w e_0
&& \text{by $[v, e_1] = 0$ and $v v^*= \beta_\infty (p_2)$} \notag \\
& = e_0 w^* \beta_\infty (p_2) w e_0
&& \text{by $e_0 w^* e_1 = e_0 w^*$}\notag \\
& = e_0 q_1 p_2 e_0 = r_0
&& \text{by \eqref{eq:wvar} and $w^* w = q_1$},\label{eq:zz0}\\[3pt]
z z^*
& = e_1 v^* w e_0 w^* v e_1\notag\\
& = e_1 v^* e_1 \beta_\infty (q_2) v e_1
&& \text{by $w e_0  = e_1 w$ and $w w^* = \beta_\infty (q_2)$} \notag \\
& = e_1 v^* \beta_\infty (q_2) v e_1
&& \text{by $[v, e_1] = 0$}\notag \\
& = e_1 p_1 \beta_\infty (q_2) e_1 = r_1
&& \text{by \eqref{eq:qcomm} and $v^* v = p_1$}.
\label{eq:zz1}
\end{align}

For $b\in A$, applying the first relation in \eqref{eq:twoint} to $b^*$
and taking adjoints gives $v^*\beta(b)=bv^*$. Hence
\[
 v^*wb=v^*\beta(b)w=bv^*w.
\]

Since $e_0, e_1$ commute with constant $A$, so does $z$, and 
consequently so do $r_0 = z^* z$ and $r_1 = z z^*$. 
The assignment $e_{0 0} \mapsto r_0$, $e_{1 1} \mapsto r_1$,
$e_{1 0} \mapsto z$, and $e_{0 1}\mapsto z^*$, defines a $*$-homomorphism
$\varphi \colon M_2 \to A_\infty \cap A'$. In fact, we have $z = r_1 z r_0$, so
$z^2 = r_1 z r_0 r_1 z r_0 = 0$ and $(z^*)^2 = 0$, while
$z^* z = r_0$ and $z z^* = r_1$.

Set
\begin{align*}
D_j = {} & 1 - e_{0, j} - e_{1, j} \\
& + e_{0, j}(1 - p_{2, j}) e_{0, j}
+ e_{0, j} p_{2, j}(1 - q_{1, j}) p_{2, j} e_{0, j} \\
& + e_{1, j} (1 - p_{1, j}) e_{1, j}
+ e_{1, j} p_{1, j} (1 - \beta (q_{2, j})) p_{1, j} e_{1, j}.
\end{align*}
Now, we compute 
\[
D_j = 1 - e_{0, j} p_{2, j} q_{1, j} p_{2, j} e_{0, j}
- e_{1, j} p_{1, j} \alpha (q_{2, j}) p_{1, j} e_{1, j}
\]
and 
\begin{align*}
\pi_\infty ((D_j)_{j \geq 1})
& = (1 - e_0 - e_1) + e_0 (1 - p_2) + e_0 p_2 (1 - q_1) \\
& \quad + e_1 (1 - p_1) + e_1 p_1 (1 - \beta_\infty (q_2)) \\
& = 1 - r_0 - r_1.
\end{align*}

By using \eqref{eq:fivec}, we have 
\begin{align*}
D_j & \precsim_A
(1 - e_{0, j} - e_{1, j}) \oplus(1 - p_{2, j}) \oplus (1 - q_{1, j})
\oplus (1 - p_{1, j}) \oplus (1 - \alpha (q_{2, j}))\\
& \precsim_A c \oplus c \oplus d \oplus c \oplus \alpha (d)
\precsim_A c \oplus c \oplus c \oplus c \oplus c \precsim_A x,
\end{align*}
The homomorphism
$\varphi \colon M_2 \to A_\infty \cap A'$ and the element $D_j$ satisfy 
Lemma \ref{lem:lift} with $D = A$ and $d_j = D_j$ there. Hence, we obtain
the desired homomorphism $\psi \colon M_2 \to A$. Now, Proposition 2.8 
of \cite{hirsh} implies tracial $\mathcal{Z}$-stability of $A$.
\end{proof}

We record the following results. Their proofs follow those of
Proposition 6.1 of \cite{phillips} and of Proposition 4.7 and 
Theorem 4.11 of \cite{agjp}, respectively,
and we omit their proofs. 

\begin{lem}\label{lem:qt}
Let $A$ be a simple separable unital infinite-dimensional 
$C^*$-algebra, and let $\gamma\in\Aut(A)$ be tracially 
approximately inner. Then $\tau \circ \gamma = 
\tau$ for every $\tau \in \mathrm{QT} (A)$.
\end{lem}

\begin{lem}\label{prop:controlled}
Let $A$ be a simple separable unital infinite dimensional stably finite
C*-algebra which is tracially $\mathcal{Z}$-stable. Let
$\alpha \in \mathrm{Aut} (A)$ have the tracial Rokhlin property.
Suppose that there is an integer $m \geq1$ such that
$ \tau \circ \alpha^m = \tau$ for all $\tau \in \mathrm{QT} (A)$.
Then $\alpha$ has the controlled generalized tracial Rokhlin property
and $A \rtimes_\alpha \mathbb{Z}$ is simple and tracially 
$\mathcal{Z}$-stable.
\end{lem}

\begin{thm}\label{thm:fixed}
Let $A$ be a simple separable unital infinite dimensional stably finite
$C^*$-algebra, and let $\alpha\in\Aut(A)$ have the tracial Rokhlin property. 
Suppose $\alpha^m$ is tracially approximately inner
for some integer $m \geq1$. Then $A$ and $A\rtimes_\alpha \mathbb{Z}$ 
are simple tracially $\mathcal{Z}$-stable.
\end{thm}

\begin{proof}
Set $\beta=\alpha^m$. It can be seen that $\beta$ has the 
tracial Rokhlin property. Now, apply Theorem \ref{prop:A} 
to $\beta$, we have tracial $\mathcal{Z}$-stability of $A$.
By Lemma \ref{lem:qt}, we have $\tau \circ \alpha^m = \tau$ for every
$\tau \in \mathrm{QT}(A)$. All hypotheses of Lemma~\ref{prop:controlled}
now hold for $\alpha$, therefore we have simplicity and
tracial $\mathcal Z$-stability of the crossed product.
\end{proof}

\begin{rmk}
We expect that Theorem \ref{thm:fixed} is true when $\alpha$
is nearly tracially approximately inner.
\end{rmk}

\section{Local cyclic implementation and \texorpdfstring{$\mathcal{Z}$}{Z}-stability
with application for crossed products} \label{LCIZsta}

Our main motivation source for the following definition is 
the covariant pair in the proof of Theorem 1.1 in \cite{hirsh}. 

\begin{dfn} \label{LCI}
Let $A$ be a unital C*-algebra. We say that $A$ has 
\emph{local cyclic implementation}, if there is an integer
$m \geq 2$, a compact metrizable space $X$, and a homeomorphism
$h \colon X \to X$, generating a free action of $\mathbb{Z}/ m \mathbb{Z}$, 
with the following property. Let $\sigma$ be the action of $\mathbb{Z}$
on $C (X)$ given by $\sigma (f) = f \circ h^{-1}$. 
For every $\varepsilon>0$, every finite subset $F \subseteq A$, every finite 
subset  $L \subseteq C (X)$, there exist a unital completely positive 
map $\varphi \colon C (X) \to A$ and a unitary $v \in A$ 
satisfying
\begin{enumerate}\label{eq:lc}
\item \label{lcphifh1}
$\|\varphi (f g) - \varphi (f) \varphi (g)\| < \varepsilon$ for all $f, g \in L$.
\item \label{lcphifa2}
$\| \varphi (f) a - a \varphi (f) \| <\varepsilon$ for all $f \in L$ and $ a \in F$.
\item \label{lcva3}
$\| v a - a v\| < \varepsilon$ for all $a \in F$.
\item \label{lcvphiv4}
$\| v \varphi (f) v^* - \varphi (\sigma (f))\| < \varepsilon$ for all $f \in L$.
\end{enumerate}
\end{dfn}

Set $e (s) = \mathrm{exp}(2\pi i s)$. Let $m \geq 2$ and set
\[
\lambda = e (\frac{1}{m}),\qquad 
h_m(z) = \lambda^{-1} z,\qquad \sigma_m (f) (z) = f (\lambda z).
\]
This action is free, since $\lambda^k z = z$ for $z \in \mathbb{T}$ exactly when
$m$ divides $k$.

The following is a sufficient criterion for local cyclic implementation.
\begin{lem}\label{lem:pairs}
Let $A$ be a unital C*-algebra. Suppose there are sequences of unitaries
$(x_j)_{j \geq 1},(y_j)_{j \geq 1}$ in $A$ such that
\begin{enumerate}
\item \label{x_j}
$\lim_{j\to\infty}\|[x_j,a]\|=0$ for every $a\in A$.
\item \label{y_j}
$\lim_{j\to\infty}\|[y_j,a]\|=0$ for every $a\in A$.
\item \label{x_j_y_j}
$\lim_{j\to\infty}\|y_jx_jy_j^*-\lambda x_j\|=0$.
\end{enumerate}
Then $A$ has local cyclic implementation.
\end{lem}

\begin{proof}
Let $F \subseteq A$ and $L \subseteq C(\mathbb{T})$ be finite 
sets and $\varepsilon>0$. Set $v_j = y_j$. Since $x_j$ 
is unitary, its spectrum lies in $\mathbb{T}$. By restricting
to the spectrum followed by the continuous functional 
calculus we get a unital $*$-homomorphism. This yields the 
unital $*$-homomorphism $\varphi_j \colon C (\mathbb{T}) \to A$ 
given by $\varphi_j (f) = f(x_j)$. 

Set $M = \mathrm{max} (\{1\} \cup\{\|a\|\colon a \in F\})$.
Let $p (z)= \sum_{k = - N}^{N} c_k z^k$ be a 
Laurent polynomial and set $K(p) = \sum_k |k||c_k|$. We have
$\|[x_j^k,a]\|\le |k|\|[x_j,a]\|$. For negative powers we use
$[x_j^*,a]=-x_j^*[x_j,a]x_j^*$.

 For each $f \in L$, choose
$p_f$ with $\|f - p_f\|_\infty < \frac{\varepsilon}{4M}$, by the complex
Stone-Weierstrass theorem. Set $K = \max(\{1\}\cup \{K (p_f) \colon f \in L\})$.
Set $\delta_j = \|y_j x_j y_j^* - \lambda x_j\|$.
Since $F$ is finite, by using hypotheses \eqref{x_j}, \eqref{y_j}, 
and \eqref{x_j_y_j}, there is $j$ such that for $a \in F$, we have
\begin{equation}\label{eq:approx}
K \delta_j < \varepsilon/2,\qquad
K \|[x_j,a]\|<\varepsilon/2, \quad \mbox{and}\quad \|[y_j,a]\|< \varepsilon.
\end{equation}
We have the following
\begin{enumerate}
\item 
Let $f, g \in L$, we have $(f g) (x_j) = f(x_j) g(x_j)$. 
Hence, $\varphi_j (f g) = \varphi_j (f) \varphi_j (g)$.
\item 
By using \eqref{eq:approx} and the obtained bound for the first term, we have 
\begin{equation} \label{eq:CentralVarphi}
\begin{split}
\|[\varphi_j (f), a]\| = \|[f (x_j), a]\|
&\leq 2\|a\|\|f - p_f\|_\infty + K (p_f) \|[x_j, a]\| \\
&<  \frac{\varepsilon}{2}
+  \frac{\varepsilon}{2} = \varepsilon.
\end{split}
\end{equation}
\item 
By using \eqref{eq:approx}, $\|[v_j,a]\|=\|[y_j,a]\| < \varepsilon$ for
every $a \in F$.
\item 
By using \eqref{eq:approx} and the obtained bound for the first term of 
the last line, we have
\begin{align*}\label{eq:cov-f}
\|v_j \varphi_j (f) v_j^* - \varphi_j (\sigma_m (f))\| 
& = 
\| f (y_j x_j y_j^*) - f (\lambda x_j) \| \\
& \leq \| (f - p_f) (y_j x_j y_j^*) \| + \| p (y_j x_j y_j^*) - p_f (\lambda x_j)\| \\
& +  \| (f - p) (\lambda x_j) \| \\
& \leq 2 \| f - p_f\|_\infty + K (p_f) \delta_j < \frac{\varepsilon}{2} + \frac{\varepsilon}{2}
=\varepsilon.
\end{align*}
\end{enumerate}
We have satisfied all conditions of the definition of local cyclic implementation.
\end{proof}

\subsection{Examples of local cyclic implementation}
In this subsection, we give an example that satisfies local cyclic implementation. 

The following fact is known. Let $x$ be a unitary in a unital C*-algebra $A$.
Let $\mu, \nu \in \mathbb{T}$. Functional calculus implies the following:
\begin{equation}\label{eq:scalar}
\|f (\mu x) - f (\nu x)\|
= \sup_{z \in \mathrm{sp} (x)}| f (\mu z) - f (\nu z)|
\leq \omega_f (|\mu - \nu|),
\end{equation}
where $\omega_f (t) = \sup\{|f (z) - f (w)| \colon z, w 
\in \mathbb{T},\ |z - w| \leq t\}$.

\begin{exa}\label{ex:rot}
Let $\theta \in \mathbb{R} \setminus \mathbb{Q}$. Let $A_\theta$ be the universal
unital $C^*$-algebra generated by unitaries $U, V$ with $V U = e (\theta) U V$.
For every integer $m\geq 2$, $A_\theta$ has local cyclic implementation. 
\end{exa}

\begin{proof}
Fix $m \geq 2$, finite sets $F \subseteq A_\theta$, $L \subseteq C (\mathbb{T})$, and
let $\varepsilon>0$. Take $x = U^p$ and $v = V^q$.
Since $V U = e (\theta) U V$, we have $V^q U^p = e (p q \theta) U^p V^q$ for
positive integers $p, q$. In particular,
\[
\|[x, V]\| =  |e (p \theta) - 1|, \quad \|[v, U]\| = |e (q \theta) - 1|,
 \quad \mbox{and} \quad
v x v^* = e (p q \theta) x.
\]
Thus we want $e (p \theta), e (q \theta)$  close to $1$ for centrality and 
$e (p q \theta)$ close to $\lambda$ for covariance.

Since $\theta$ is irrational, it is known that every sequence $(e(n \theta))_n$ is dense
in the circle. 
For each $j \geq 1$, choose $p_j > j$ such that $|e(p_j \theta) - 1| < \frac{1}{j}$.
Now choose the $p_j$-th root $w_j = e (\frac{1}{m p_j})$ of $\lambda$.
This particular root tends to $1$. By density again, choose $q_j \geq 1$
with $|e(q_j \theta) - w_j| < \frac{1}{j p_j}$. Then, $e (q_j \theta) \to 1$ as 
$j \to \infty$. For $z, w \in \mathbb{T}$, we have
\[
|e (p_j q_j \theta) - \lambda|
= |e (q_j \theta)^{p_j} - w_j^{p_j}|
\leq p_j |e (q_j \theta) - w_j| <\frac{1}{j}.
\]

Set $x_j = U^{p_j}$ and $v_j = V^{q_j}$, which commute asymptotically
with $U$ and $V$, respectively, and hence, with every $*$-polynomial
in $U,V$. Density extends this to all $a \in A_\theta$.
Let $\varphi_j (f) = f (x_j)$ be as in Lemma \ref{lem:pairs}.
\begin{enumerate}
\item 
$\varphi_j$ is a unital $*$-homomorphism by functional calculus.
\item 
By \eqref{eq:CentralVarphi}, centrality of $x_j$ implies
$\lim_{j \to \infty}\|[f(x_j),a]\|= 0$ for every $f\in L$ and $a\in F$.
\item 
By centrality of $v_j$, we have $\lim_{j \to \infty} \|[v_j, a]\| = 0$
for every $a\in F$.
\item 
Set $\mu_j = e (p_j q_j \theta)$. Since $v_j x_j v_j^* = \mu_j x_j$,
by using equation \eqref{eq:scalar}, for each $f\in L$, we have
\[
\|v_j \varphi_j (f) v_j^* - \varphi_j (\sigma_m (f))\|
=\|f (e (p_i q_j \theta) x_j) - f (\lambda x_j)\|
\leq \omega_f (|e (p_i q_j \theta) - \lambda|) \to 0,
\]
as $j \to \infty$.
\end{enumerate}
This proves that $A_\theta$ has local cyclic implementation.
\end{proof}

In the following theorem, for the implication of local cyclic implementation to 
$\mathcal{Z}$-stability, the idea of proof is essentially the proof of Theorem 
1.1 of \cite{hirsh}. We briefly bring it here. However, in the proof of Theorem 
\ref{prop:compact} below, we give more details about getting $\mathcal{Z}$-stability.

\begin{thm}\label{thm:equiv}
Let $A$ be a unital separable C*-algebra. Then, $A$ has local cyclic 
implementation if and only if $A \cong A \otimes \mathcal{Z}$.
\end{thm}

\begin{proof}
Let $A \cong A \otimes \mathcal{Z}$ and $\beta$ be the bilateral shift on 
$B := \bigotimes_{k \in \mathbb{Z}} \mathcal{Z}$, sending the $k$th 
tensor factor to the $(k+1)$st. Since $\mathcal{Z}$ is strongly self-absorbing, 
by Corollary 1.11 of \cite{tw}, we have $B \cong \mathcal{Z}$. By proof of 
Corollary 3.5 of \cite{gz}, the shift action is strongly outer.  Now,
by applying Theorem 2.14 of \cite{gz} to the group $\mathbb{Z}$ 
with trivial normal subgroup $H=\{1\}$, we get 
$\mathrm{dim}_{\mathrm{Rok}}^{\mathrm{c}}(\beta, H) \leq 2$.

Take $n=2$ in Definition 2.1(i) of \cite{gz}.
Set $\delta_s = \chi_{\{s\}} \in C(\mathbb{Z} / 2 \mathbb{Z})$ 
for the characteristic function of $\{s\}$, where $s = \bar{0}, \bar{1}$. 
Translation by $\bar{1}$ induces the automorphism 
$\lambda (\delta_s) = \delta_{s + \bar1}$.
There are cpc order zero maps
\[
\varphi^{(l)} \colon (C (\mathbb{Z} / 2 \mathbb{Z}), \lambda) \to
(B_\omega \cap B', \beta_\omega), \qquad l = 0, 1, 2,
\]
with commuting ranges, $\sum_{l = 0}^2 \varphi^{(l)} (1) = 1$, and
$\beta_\omega \circ \varphi^{(l)} = \varphi^{(l)} \circ \lambda$.
The two elements of the $(l + 1)$st tower are
$a_{l+1}^+ = \varphi^{(l)}(\delta_{\bar{0}})$ and $
a_{l+1}^- = \varphi^{(l)}(\delta_{\bar{1}})$.
Within each color the two positive contractions are orthogonal because
$\delta_{\bar0}\delta_{\bar1}=0$ and $\varphi^{(l)}$ has order zero.
Since $\delta_{\bar{0}} + \delta_{\bar{1}} = 1$ and $\lambda$ exchanges them,
for $1 \leq i \leq 3$, we have
\begin{equation}\label{eq:imp-period-two-towers}
a_i^+ a_i^- = 0,\quad
\sum_{i = 1}^3(a_i^+ + a_i^-) = 1,\quad
\mbox{and} \quad
\beta_\omega(a_i^{\pm}) = a_i^{\mp}.
\end{equation}

By Corollary 1.12 of \cite{tw}, the unital endomorphisms $\id_B$ and
$\beta$ of the strongly self-absorbing algebra $B$ are approximately
unitarily equivalent . Take a dense sequence $(b_j)$ in the unit
ball of $B$ and choose $u_n \in \mathcal{U} (B)$ with
\[
\max_{1 \leq j \leq n}\|u_n b_j u_n^* - \beta (b_j)\| < \frac{1}{n}.
\]
By density, $u = [(u_n)]$ satisfies $u b u^* = \beta (b)$ for every $b\in B$.
We want to find towers that also commute with $u$. Write
$a_i^\pm=[(a_{i,k}^\pm)_k]$ with positive contractions $a_{i,k}^\pm\in B$.
An element $[(z_k)]$ of $B_\omega$ is zero precisely when
$\lim_{k\to\omega}\|z_k\|=0$, so \eqref{eq:imp-period-two-towers}
and pairwise commutation of the $a_i^\pm$ imply
\begin{enumerate}
\item
$\lim_{k \to \omega}\| a_{i, k}^+ a_{i, k}^- \| =0$.
\item
$\lim_{k \to \omega}\Big\|\sum_{i = 1}^3(a_{i, k}^+ + a_{i, k}^-) - 1_B\Big\| = 0$.
\item
$\lim_{k \to \omega}\|\beta(a_{i, k}^\pm) - a_{i, k}^\mp\| = 0$.
\item
$\lim_{k \to \omega}\|[a_{i, k}^s,a_{j,k}^t]\| = 0$.
\end{enumerate}
for all $1 \leq i, j \leq 3$ and signs $s, t \in \{+, -\}$.

Fix $n \geq 1$. As $k$ varies, $u_n, b_1, \ldots, b_n$ are fixed elements of
$B$. Since $a_i^\pm \in B_\omega \cap B'$, we also have
$\lim_{k \to \omega}\|[a_{i, k}^\pm, c]\| = 0$ for each
$c \in\{u_n, b_1, \ldots, b_n\}$. Therefore, there is $k(n)$ such that
$\| a_{i, k (n)}^\pm u_n - u_n a_{i, k (n)}^\pm\| < \frac{1}{n}$. 
We can choose $k (n)$ in a way that all the above norms are less that $\frac{1}{n}$.
Now,  set $e_{i, n}^\pm = a_{i, k (n)}^\pm$ for $1 \leq i \leq 3$.
Thus the new elements $e_i^\pm = [(e_{i, n}^\pm)_n]$, commute pairwise 
and satisfy \eqref{eq:imp-period-two-towers}. By $\|[e_{i,n}^\pm,u_n]\| 
< \frac{1}{n}$, we have $[e_i^\pm, u] = 0$. For each fixed $j$, we 
have $\|[e_{i, n}^\pm, b_j]\| < \frac{1}{n}$ for all $n \geq j$, so 
$[e_i^\pm, b_j]=0$. By density, $e_i^\pm \in B_\omega \cap B' \cap \{u\}'$.

Let $E = C^*(1, e_1^\pm, e_2^\pm, e_3^\pm) \subseteq F_\omega (B) \cap \{u\}'$.
The period-two tower relations imply
\[
\beta_\omega (e_i^+) = e_i^- \quad \mbox{and} \quad \beta_\omega(e_i^-)=e_i^+,
\]
for $1 \leq i \leq 3$. Thus $\beta_\omega$ permutes the generators of $E$, and so 
$\beta_\omega (E) = E$. Its square fixes each generator and hence fixes $E$ pointwise. 

Set $\bar{n} = n + 2 \mathbb{Z}$. If $\bar{m} = \bar{n}$, then
$m = n + 2k$ for some $k \in \mathbb{Z}$, so for every $a \in E$,
\[
\beta_\omega^m (a) = \beta_\omega^n \big((\beta_\omega^2)^k (a)\big)
=\beta_\omega^n (a).
\]
Thus the value $\beta_\omega^n(a)$ depends only on $\bar{n}$. Therefore,
we define the quotient action by $\bar{\beta} \colon \mathbb{Z} / 2 \mathbb{Z} \to 
\mathrm{Aut}(E)$, given by $\bar{n} \mapsto \bar{\beta}_{\bar{n}}$ and set 
$\bar{\beta}_{\bar{n}}(a) := \beta_\omega^n (a)$,
for $a \in E$. In particular, for $a=[(a_k)_k]\in E$, the two classes $\bar0=2\ZZ$ and
$\bar1=1+2\ZZ$ act by
\[
\bar{\beta}_{\bar{0}}(a) = a \quad \mbox{and} \quad
\bar{\beta}_{\bar{1}}(a) = \beta_\omega (a) = [(\beta (a_k))_k].
\]
The identity $\beta_\omega^{m + n} = \beta_\omega^m \circ \beta_\omega^n$
yields $\bar{\beta}_{\overline{m + n}}=\bar{\beta}_{\bar{m}} \circ \bar{\beta}_{\bar{n}}$,
as required for an action.

Let $\mathcal{U}$ be the universal unital C*-algebra of commuting towers
described on page 428 of \cite{ghs} for $G = \mathbb{Z} / 2 \mathbb{Z}$ 
and $d = 2$. Its six generators $f_s^{(l)}$, with
$s = \bar{0}, \bar{1}$ and $l = 0, 1, 2$, are commuting positive contractions.
Their sum is $1$, and $f_{\bar{0}}^{(l)} f_{\bar{1}}^{(l)} = 0$ for each $l$.
Write $\rho$ for the automorphism of $\mathcal{U}$ sending $f_s^{(l)}$ to
$f_{s + \bar{1}}^{(l)}$. By Lemma 4.25 of \cite{ghs}, there is an equivariant 
$*$-isomorphism $\kappa \colon \mathcal{U} \to C (S^2)$ such that 
$\kappa \circ \rho = \sigma \circ \kappa$, where $\sigma (g) = g \circ \tau^{-1}$ 
and $\tau (x) = - x$.

The reindexed towers in $E$ satisfy the defining relations of $\mathcal{U}$.
Its universal property therefore gives a unique unital $*$-homomorphism
$ \pi \colon \mathcal{U} \to E$ such that $\pi (f_{\bar{0}}^{(l)}) = e_{l + 1}^+$
and $\pi (f_{\bar{1}}^{(l)}) = e_{l + 1}^-$, for $0 \leq l \leq 2$.
Define
\[
\psi = \pi \circ \kappa^{-1} \colon C (S^2) \to E .
\]
The range $\pi (\mathcal{U})$ is a closed unital C*-subalgebra of $E$
containing all six $e_i^\pm$. Since these generate $E$, we have
$\pi (\mathcal{U}) = E$. As $\kappa^{-1}$ maps onto $\mathcal{U}$, it follows
that $\psi (C (S^2)) = \pi (\mathcal{U}) = E$.

On each generator of $\mathcal{U}$ we have
$\bar{\beta}_{\bar{1}} (\pi (f_s^{(l)})) = \pi (f_{s + \bar{1}}^{(l)})
= \pi (\rho (f_s^{(l)}))$, because $\bar{\beta}_{\bar{1}}$ exchanges the two
elements of each tower. Thus $\bar{\beta}_{\bar{1}} \circ \pi = \pi \circ \rho$
on $\mathcal{U}$. By using $\bar{\beta}_{\bar{1}} = \beta_\omega|_E$ and
$\rho \circ \kappa^{-1} = \kappa^{-1} \circ \sigma$, we have 
\[
\beta_\omega (\psi (g)) = \pi \big(\rho (\kappa^{-1} (g))\big)
= \psi (g \circ \tau^{-1}),
\]
for $g \in C (S^2)$. 

For each $n$, approximate innerness of $\beta$ gives $v_n\in\mathcal U(B)$
such that $\|v_n d v_n^* - \beta (d)\| < \frac{1}{n}$ for every
\[
d \in \{b_1, \ldots, b_n\} \cup \{e_{i, n}^+, e_{i, n}^- \colon 1 \leq i \leq 3\}.
\]
Thus $v = [(v_n)]$ satisfies $v b v^* = \beta (b)$ for $b \in B$ by density,
and $v e_i^\pm v^* = \beta_\omega (e_i^\pm) = e_i^\mp$ for each $i$. 
Set $w = u^*v$. By using $ubu^*=\beta(b)$
in the first line and $[u, e_i^\mp] = 0$ in the second line, we have
\[
\begin{aligned}
w b w^* & = u^* (v b v^*) u = u^* \beta (b) u = b, && \\
w e_i^\pm w^* & = u^* (v e_i^\pm v^*) u = u^* e_i^\mp u = e_i^\mp,
&&
\end{aligned}
\]
for $b \in B$ and $1 \leq i \leq 3$.

The first identity gives $w \in F_\omega (B)$. The second shows that
$\mathrm{Ad} (w)$ and $\beta_\omega$ agree on the generators of 
$E$ and hence on $E = \psi (C (S^2))$. Applying this to $\psi (g)$ gives
\[
w \psi (g) w^* = \beta_\omega (\psi (g)) = \psi (g \circ \tau^{-1}),
\]
for $g \in C (S^2)$. Since $B \cong \mathcal{Z}$ and $A$ absorbs $\mathcal{Z}$,
we have a $*$-isomorphism
$\gamma \colon A \otimes B \to A$. The second factor embedding
$b \mapsto \gamma(1_A \otimes b)$ induces a unital $*$-homomorphism
\[
j \colon F_\omega (B) \to F_\omega (A),
\]
given by $j ([(z_n)]) = [(\gamma(1_A \otimes z_n))]$.
To see why its values are central, fix $z=[(z_n)]\in F_\omega(B)$.
For $a\in A$ and $b\in B$, we have
$[1_A \otimes z_n, a \otimes b] = a \otimes [z_n, b]$
and since $\|a \otimes[z_n, b]\| \leq \|a\| \|[z_n, b]\|$, it yields 
$\lim_{n \to \omega} \|a \otimes[z_n, b]\| =0$.

Finite tensor sums are dense in $A \otimes B$, and $(z_n)_n$ is bounded,
so the same limit holds for every element of $A \otimes B$.
Applying $\gamma$ yields $[j (z), a'] = 0$ for every $a' \in A$.
Since $\psi (C (S^2)) \subseteq F_\omega (B)$, we can define
$\Phi = j \circ \psi \colon C(S^2) \to F_\omega (A)$ and $W = j (w)$. 
Applying $j$ to the preceding covariance identity implies
$W \Phi (g) W^* = \Phi (g \circ \tau^{-1})$. The unitaries
$V_n := \gamma (1_A \otimes u_n^* v_n) \in A$ represent $W$.

Set $m = 2$, consider the space $S^2$, and $\sigma (g) = g 
\circ \tau^{-1}$. The antipodal homeomorphism $\tau$ generates a 
free action of $\mathbb{Z} / 2 \mathbb{Z}$. Let $F \subseteq A$ and 
$L \subseteq C(S^2)$ be finite sets and $\varepsilon>0$. 
By using Choi-Effros lifting theorem, Theorem 3.10 of \cite{ce},
we have a cpc lift $C (S^2) \to \ell^\infty (\mathbb{N}, A)$, 
given by $g \mapsto (T_n (g))_n$, where each coordinate map $T_n \colon 
C (S^2)\to A$ is a cpc map. Fix $x_0 \in S^2$ and for every $n$, define
\[
\varphi_n \colon C(S^2) \to A
\]
with $\varphi_n (g) = T_n (g) + g (x_0) (1_A - T_n (1))$. It can be seen that
$\varphi_n (1) = 1_A$. Also, $[(T_n (1))] = \Phi (1)=1_{A_\omega}$ implies 
that $\lim_{n \to \omega} \|1_A - T_n (1)\| = 0$. For every $g \in C (S^2)$, 
we have
\[
\| \varphi_n (g) - T_n (g)\| = |g (x_0)| \|1_A - T_n (1)\| \leq \|g\|_\infty 
\|1_A - T_n (1)\|,
\]
therefore, $\lim_{n \to \omega} \| \varphi_n (g) - T_n (g)\| = 0$ and we have 
$[(\varphi_n(g))_n] = [(T_n(g))_n] = \Phi (g)$ for every $g \in C (S^2)$.

So far we get the following, in $A_\omega$ the four required 
relations hold exactly. Indeed, $\Phi$ is a $*$-homomorphism, so 
$\Phi (g h) = \Phi (g) \Phi (h)$. Both $\Phi (g)$ and $W$ belong to 
$A_\omega \cap A'$, so $[\Phi(g), a] = [W, a] = 0$ for every
$a\in A$. Finally, $W \Phi (g) W^* = \Phi (\sigma (g))$ by covariance.
To pass to $A$, we use the representatives $\Phi (g) = [(\varphi_n (g))_n]$,
$W = [(V_n)_n]$, and the constant sequence $(a)_n$ for $a \in A$.
We have the following:
\begin{enumerate}[label=(\arabic*),ref=\arabic*,series=LC-Zst]
\item 
$\big[(\varphi_n (g h) - \varphi_n (g) \varphi_n (h))_n\big]
= \Phi (g h) - \Phi (g) \Phi (h) = 0$.
\item
$\big[(\varphi_n (g) a - a \varphi_n (g))_n\big]
= \Phi (g) a - a \Phi (g) = 0$.
\item
$\big[(V_n a - a V_n)_n\big]
= W a - a W = 0$.
\item
$\big[(V_n \varphi_n (g) V_n^* - \varphi_n (\sigma (g)))_n\big]
= W \Phi (g) W^* - \Phi (\sigma (g)) = 0$.
\end{enumerate}
A sequence represents zero in $A_\omega$ precisely when its norm tends
to zero along $\omega$. Applying this to the four above identities implies:
\begin{enumerate}[resume=LC-Zst]
\item \label{phigh}
$\lim_{n \to \omega}\|\varphi_n (g h) - \varphi_n (g) \varphi_n (h)\|=0$, 
for all $g, h \in L$.
\item \label{phia}
$\lim_{n \to \omega}\|[\varphi_n (g), a]\| = 0$ for all $g \in L$ and  $a \in F$.
\item \label{Va}
$\lim_{n \to \omega}\|[V_n, a]\| = 0$ for all $a \in F$.
\item \label{Vphig}
$\lim_{n \to \omega}\|V_n \varphi_n (g) V_n^* - \varphi_n (\sigma (g))\| = 0$ 
for all $g \in L$.
\end{enumerate}
For \eqref{phigh}, \eqref{phia}, \eqref{Va}, and \eqref{Vphig},
write $I_1 (g, h)$, $I_2 (g, a)$, $I_3 (a)$, and $I_4 (g)$, respectively, 
for the sets of indices $n$ at which the indicated norm is less than 
$\varepsilon$. For example, $I_2 (g, a) = \{n \in \mathbb{N} \colon 
\|[\varphi_n (g), a]\| < \varepsilon\}$ and so on. Each set belongs to 
$\omega$ by the corresponding limit. Set
\[
I=
\Big(\bigcap_{g, h \in L} I_1 (g, h) \Big)
\cap \Big(\bigcap_{\substack{g\in L\\ a \in F}} I_2 (g, a) \Big)
\cap \Big(\bigcap_{a \in F} I_3 (a) \Big)
\cap \Big(\bigcap_{g \in L} I_4 (g) \Big).
\]
Since $F$ and $L$ are finite, only finitely many sets occur in this
intersection. An ultrafilter is closed under finite intersections, so
$I \in \omega$ and $I \neq \varnothing$. Choose $n_0 \in I$.
Then, the unital completely positive map $\varphi = \varphi_{n_0} 
\colon C (S^2) \to A$ and the unitary $V = V_{n_0}\in A$ satisfy 
conditions of Definition \ref{LCI} simultaneously for the given 
$F$, $L$, and $\varepsilon$.

suppose $A$ satisfies Definition \ref{LCI} with $m$, $X$, and $\tau$. 
Choose increasing finite sets $F_n$ and $L_n$ with dense unions in the 
unit balls of $A$ and $C(X)$ respectively. Apply the four conditions with 
$\varepsilon = \frac{1}{n}$, obtaining $\varphi_n$ and $v_n$. Define
\[
\Phi (f) = [(\varphi_n (f))_n] \quad \mbox{and} \quad V = [(v_n)_n].
\]
The maps are contractive, linear, unital. Condition \eqref{lcphifh1} 
makes $\Phi (f h) = \Phi (f) \Phi (h)$ first on the dense sets and then 
everywhere by continuity of multiplication. Conditions \eqref{lcphifa2} 
and \eqref{lcva3} imply that $\Phi (C(X))$ and $V$ are in $F_\omega(A)$. 
Finally \eqref{lcvphiv4} implies $V \Phi (f) V^* = \Phi (\sigma (f))$ 
for every $f$ by density and contractivity.

\begingroup
\spaceskip=\fontdimen2\font plus .23em minus \fontdimen4\font\relax
This identity provides a unital surjection from $C(X) \rtimes_\sigma 
\mathbb{Z}$ onto $S = C^*(\Phi (C(X)), V)$. Every orbit has precisely 
$m$ points. By Proposition 1.3 of \cite{hirsh}, the crossed product is 
$m$-homogeneous. If $\pi$ is irreducible on $S$, its composition with
the surjection is irreducible on the same Hilbert space. Thus $S$ is 
$m$-homogeneous. As a quotient of a separable crossed product it is 
separable. It is subhomogeneous, contains $1_{F_\omega(A)}$, and 
has no characters since $m \geq 2$. Now, by Theorem 2.5 of \cite{KRCentral},
it follows that $A \cong A \otimes \mathcal{Z}$.
\par\endgroup
\end{proof}

In the following theorem, in spite of knowing equivalence of 
$\mathcal{Z}$-stability and local cyclic implementation, by 
Theorem \ref{thm:equiv}, we give a direct proof of $\mathcal{Z}$-stability 
of $A^\alpha$, jsut by using Definition \ref{LCI} and imitate the method 
of proof of Theorem 1.1 \cite{hirsh}, in which the author used Proposition 1.3
in that paper.
\begin{thm}\label{prop:compact}
Let $A$ be a separable unital C*-algebra, let $G$ be a second countable 
compact group, and let $\alpha \colon G \to \Aut(A)$ be an action
with the Rokhlin property. If $A^\alpha$ has local cyclic implementation, 
then both $A^\alpha$ and $A\rtimes_\alpha G$ are 
$\mathcal{Z}$-stable. 
\end{thm}

\begin{proof}
Fix a free ultrafilter $\omega$ on $\mathbb{N}$. By Theorem 2.5 
of \cite{KRCentral}, $A^\alpha$ absorbs $\mathcal{Z}$ when 
$A^\alpha_\omega \cap (A^\alpha)'$ contains a separable subhomogeneous 
C*-subalgebra with unit $1_{A^\alpha_\omega}$ and no characters. 
Let $m, X, h$ be as in Definition \ref{LCI} and set $\sigma (f) = f \circ h^{-1}$. 
We shall realize such a subalgebra as a quotient of 
$C (X) \rtimes_\sigma \mathbb{Z}$.

Take sequences $(a_j)_j$ and $(f_j)_j$ dense
in the unit balls of $A^\alpha$ and $C (X)$, respectively.
For $n \geq 1$, apply Definition \ref{LCI} with
$F_n=\{a_1, \dots, a_n\}$, $L_n=\{f_1, \dots,  f_n\}$, and 
$\varepsilon_n = \frac{1}{n}$. We get unital completely positive 
map $\varphi_n \colon C (X) \to A^\alpha$ and unitary $v_n \in A^\alpha$ such that
the following hold:
\begin{enumerate}\label{eq:lc:n}
\setcounter{enumi}{\value{TmpEnumi}}
\item
$\|\varphi_n (f_i f_j) - \varphi_n (f_j) \varphi (f_i)\| < \varepsilon_n$ for 
$f_i, f_j \in L_n$ with $i, j = 1, \ldots, n$.
\item
$\| \varphi_n (f_i) a_j - a_j \varphi_n (f_i) \| <\varepsilon_n$ for 
$f_i \in L_n$ with $i=1, \ldots, n$ and $a_j \in F_n$ with 
$j=1,\ldots, n$.
\item
$\| v_n a_j - a_j v_n\| < \varepsilon$ for $a_j \in F_n$ with 
$j=1,\ldots, n$.
\item
$\| v_n \varphi_n (f_i) v_n^* - \varphi_n (\sigma (f_i))\| < \varepsilon_n$ for
$f_i \in L_n$ with $i=1, \ldots, n$.
\setcounter{TmpEnumi}{\value{enumi}}
\end{enumerate}

 Let $f, g \in C (X)$ with $\|f\|=\|g\|=1$ and 
$a \in A^\alpha$ with $\|a\| = 1$. Choose $f_i, f_j, a_k$ such that 
$\| f - f_i\| < \frac{1}{m}$, $\| g - f_j\| < \frac{1}{m}$, 
and $\| a - a_k\| < \frac{1}{m}$. For every
$n \geq \max\{i,j, k\}$, an easy calculation shows that 
\begin{enumerate}
\setcounter{enumi}{\value{TmpEnumi}}
\item
$\|\varphi_n (f g) - \varphi_n (f) \varphi_n (g)\| <  \frac{4}{m} + \frac{1}{n}$
\item
$\|\varphi_n (f) a - a \varphi_n (f)\| <  \frac{4}{m} + \frac{1}{n}$.
\item
$\|v_n a - a v_n\| <  \frac{2}{m} + \frac{1}{n}$.
\item
$\|v_n \varphi_n (f) v_n^* - \varphi_n (\sigma (f))\| <  \frac{2}{m} + \frac{1}{n}$.
\end{enumerate}
Letting $m, n \to \infty$ implies norm convergence to zero in four above 
inequalities. Scaling provides the same conclusion for arbitrary 
$f, g \in C (X)$ and $a \in A^\alpha$. Since every $ \varphi_n$ is unital 
and contractive, the formulas $\Phi (f) = [(\varphi_n (f))]$ and $V = [(v_n)]$
define a unital contractive linear map $\Phi \colon C(X) \to A^\alpha_\omega$ and a
unitary $V \in A^\alpha_\omega$. By positivity of $\varphi_n$ we have
$\Phi (f^*) = \Phi (f)^*$.
Also, $\Phi(f_i f_j)=\Phi(f_i)\Phi(f_j)$ for every $i,j$.
Continuity of $\Phi$ and of multiplication extends this equality to the
whole unit ball, and by scaling we have it for arbitrary $f, g\in C (X)$.
Applying the same argument to the other three relations, for $a\in A^\alpha$ and 
$f \in C (X)$ yields
\[
[\Phi(f) , a] = [V, a] = 0 \quad \mbox{and} \quad  V \Phi (f) V^* = \Phi (\sigma (f)).
\]
Thus $\Phi$ is a unital $*$-homomorphism and $(\Phi, V)$ is a covariant
pair in $A^\alpha_\omega \cap (A^\alpha)'$. Write $u$ for the
canonical unitary of $B = C (X) \rtimes_\sigma \mathbb{Z}$. 
The universal property of the full crossed product provides the map
$\Pi \colon B \to A^\alpha_\omega \cap (A^\alpha)'$ such that $\Pi (f) = \Phi(f)$ 
and $\Pi (u) = V$. Its image is the unital algebra $S = C^* (\Phi (C (X)), V)$.

We want to prove that  every irreducible representation of $B$ has dimension $m$.
Fix an irreducible representation $\pi \colon B \to \mathcal{B} (\mathcal{H})$. The nonzero 
projection $\pi(1)$ has reducing range, so $\pi(1)=I_{\HH}$. Let $u$ 
be the canonical unitary of $B$ and put $U=\pi(u)$. Let 
 $q \colon X \to Y = X/ \langle h \rangle$ be the quotient map. The 
space $Y$ is compact Hausdorff. 

A continuous function on $X$ is invariant exactly when it is constant
on every orbit. Such a function descends to $Y$, and its descent is
continuous by the quotient topology. Thus $C(X)^h = q^* C (Y)$. Every
$b \circ q$ commutes with $C (X)$ and with $u$, hence is central in $B$.
Schur's lemma implies $\pi (b \circ q) = \chi (b) I_{\mathcal{H}}$, 
where $\chi$ is a character of $C(Y)$.

There is a unique $y \in Y$ with $\chi (b) = b (y)$ for all $b$. Indeed,
the functions in $\mathrm{ker} \chi$ have a common zero. Otherwise finitely
many of them, say $b_1, \ldots, b_k$, would have nonzero sets covering
the compact space $Y$. Then $\sum_i |b_i|^2$ would be an invertible
element of the proper ideal $\mathrm{ker} \chi$. At any common zero $y$, the
function $b - \chi(b)1$ vanishes, giving $\chi (b) = b (y)$. Uniqueness
follows since continuous functions separate points. Write
$O=q^{-1}(\{y\})$ for the orbit selected by $\pi$.

To show that $\pi(f)$ depends only on $f|_O$, suppose $f|_O = 0$.
We need an invariant function that dominates $|f|^2$ and still
vanishes on $O$. For this purpose take
\[
h_f (x) = \sum_{j = 0}^{m - 1}|f (h^{-j}x)|^2 .
\]
Translation permutes the $m$ terms, and the $j = 0$ term is $|f(x)|^2$.
Every summand vanishes on $O$. Thus $h_f = b \circ q$ with $b (y)=0$, 
and positivity yields $0 \leq \pi (f)^* \pi (f) \leq \pi (h_f) = b(y) I_{\mathcal{H}} = 0$. 
In particular $\pi (f)=0$ whenever $f|_O = 0$.
Thus functions agreeing on $O$ have the same image under $\pi$.
Every function on the finite closed set $O$ extends to $X$
by Tietze extension theorem, so there is a unital representation
$\rho \colon C(O) \to \mathcal{B}(\mathcal{H})$ with $\pi(f)=\rho(f|_O)$.

Now, choose $x_0 \in O$ and write $x_j = h^j x_0$ for $0 \leq j < m$.
Freeness implies that these are $m$ distinct points. The point indicators
in $C(O)$ yield orthogonal projections $P_j = \rho (1_{\{x_j\}})$
summing to $I_{\mathcal{H}}$. Since restriction to $O$ commutes with
translation, by using covariance, for $f\in C(X)$, we have
\[
U P_j U^* = P_{j + 1} \quad \mbox{and} \quad  
\pi(f) = \sum_{j = 0}^{m - 1} f (x_j) P_j.
\]
The projections are conjugate and sum to the identity, so each is
nonzero. We want to determine their rank.

The relation $u^m f u^{-m} = \sigma^m (f) = f$ shows that $u^m$ 
commutes with $C(X)$ and it also commutes with $u$. It is therefore 
central in $B$. Schur's lemma implies $U^m = \lambda I_{\mathcal{H}}$ 
with $|\lambda|=1$. Take a unit vector $\xi \in P_0 \mathcal{H}$. 
The vectors $\xi_j = U^j \xi$ are orthonormal since 
they belong to the mutually orthogonal spaces $P_j \mathcal{H}$, for $0 \leq j < m$.
In their span the generators act by
\begin{equation}\label{orbit}
\pi(f) \xi_j = f(x_j) \xi_j \quad \mbox{and} \quad
U \xi_j =
\begin{cases}
\xi_{j + 1} & 0 \leq j < m - 1,\\
\lambda \xi_0 & j = m - 1.
 \end{cases}
\end{equation}
Write $K = \mathrm{span}\{\xi_0,\dots,\xi_{m-1}\}$. The diagonal
formula makes $K$ invariant under $\pi (f)$ and $\pi (f)^*$. The shift
formula implies $U K = K$, hence $U^* K = K$. These imply that
$K$ reduces $\pi (B)$, since $C (X)$ and $u$ generate $B$. Now $K \neq 0$
and $\pi$ is irreducible, so $\mathcal{H} = K$. In particular
$P_j \mathcal{H} = \mathbb{C} \xi_j$ for each $j$. 
This proves $\dim\mathcal{H} = m$ for every irreducible $\pi$, as required.

The same dimension statement holds for $S$. Thus $S$ is $m$-homogeneous. 
It has no characters since $m \ge 2$. We conclude that $A^\alpha \cong 
A^\alpha \otimes \mathcal{Z}$. Now, we know that $A^\alpha$ and $A \rtimes_\alpha G$ 
are Morita equivalent, and thus stably isomorphic. Hence, $A \rtimes_\alpha G$ 
is $\mathcal{Z}$-stable.
\end{proof}

\subsection{Nuclear case}

\begin{thm}\label{prop:nuclear}
Let $A$ be a simple separable unital nuclear C*-algebra and let
$\alpha \colon \mathbb{T} \to \mathrm{Aut} (A)$
be an action with the Rokhlin property. If $A^\alpha$
has local cyclic implementation, then $A$ is $\mathcal{Z}$-stable.
\end{thm}

\begin{proof}
Theorem 2.3(1) of \cite{gkk} provides an approximately representable 
automorphism $\theta$ of $A^\alpha$ and an equivariant isomorphism
\[
 (A, \alpha) \cong (A^\alpha \rtimes_\theta \mathbb{Z}, \widehat{\theta}).
\]
Moreover, $A^\alpha$ is simple, again, by Theorem 2.3 and Propositions 2.8--2.9 of
\cite{gkk}. It is unital separable and nuclear.
Theorem \ref{prop:compact} implies $A^\alpha \cong A^\alpha \otimes \mathcal{Z}$.
The discrete group $\mathbb{Z}$ is amenable, so its action is amenable 
and Corollary C of \cite{g2026} implies $A^\alpha \rtimes_\theta \mathbb{Z} 
\cong (A^\alpha \rtimes_\theta \mathbb{Z}) \otimes \mathcal{Z}$.
The above equivariant isomorphism implies that $A$ is $\mathcal{Z}$-stable.
\end{proof}

\subsection{Nonnuclear case}
In this subsection, we propose a potential way to get a nonnuclear 
non-$\mathcal{Z}$-stable crossed product. For supporting the existence of 
such an example, we provide a useful result, see Theorem \ref{nonnuc} below.

\begin{thm} \label{nonnuc}
Let $D$ be a simple separable unital infinite dimensional exact
stably finite $C^*$-algebra which has local cyclic implementation. Let
$\theta \in \mathrm{Aut} (D)$ be approximately representable 
and aperiodic. Then $D \rtimes_\theta \mathbb{Z}$ is simple, 
tracially $\mathcal{Z}$-stable, and has strict comparison.
\end{thm}

\begin{proof}
Theorem \ref{thm:equiv} implies $\mathcal{Z}$-stability 
of $D$. By Theorem 5.11 and Corollary 5.12 of \cite{haag}, we have 
$\mathrm{QT} (D) = \mathrm{T} (D) \neq \varnothing$.
The simple exact $\mathcal{Z}$-stable algebra $D$
has strict comparison, by Corollary~4.6 of \cite{rordam}. 
Approximate representability provides unitaries $(u_n)_n \in D$ with
$\Ad(u_n)(d) \to \theta (d)$ for $d \in D$ and
$\norm{\theta(u_n)-u_n} \to 0$, as $n \to \infty$. 
The first limit implies $\rho \circ \theta = \rho$ for every $\rho 
\in \mathrm{T} (D)$.

Now, consider the uniform trace-kernel ideal and the tracial ultrapower as follows
\[
J_D = \left\{[(d_n)] \in D_\omega:
\lim_{n \to \omega}\sup_{\rho \in T (D)} \rho (d_n^*d_n) = 0 \right\} \quad
\mbox{and} \quad D^\omega = D_\omega / J_D .
\]
Let $\theta_\omega$ and $\theta^\omega$ denote the induced 
automorphisms. By Theorem 5.9 of \cite{g2026}, every action of 
$\mathbb{Z}$ is tracially amenable, therefore for every integer $r \geq 2$, 
there is a unital $*$-homomorphism $\varphi \colon M_r \to (D^\omega 
\cap D')^{\theta^\omega}$.

Set $E = (D_\omega \cap D')^{\theta_\omega}$ and let
$\kappa \colon D_\omega\to D^\omega = D_\omega/J_D$ be the quotient map.
For $x \in E$, its restriction $\kappa|_E$ still sends $x$ to the coset
$x + J_D$. The zero element of $D_\omega/J_D$ is the coset $J_D$ itself, so
\[
\ker (\kappa|_E)
= \{x \in E \colon x + J_D = J_D\}
= \{x \in E \colon x \in J_D\}
= E \cap J_D.
\]
Proposition 2.6 of \cite{ggnv}, applied to the action $n \mapsto \theta^n$,
gives $\kappa (E) = (D^\omega\cap D')^{\theta^\omega}$. Thus the first
isomorphism theorem yields a unital $*$-isomorphism
$\psi \colon E / (E \cap J_D) \to (D^\omega\cap D')^{\theta^\omega}$, given 
by $x + (E \cap J_D) \mapsto x + J_D$. The composition of $\varphi$ and 
$\psi ^{- 1}$ yields a unital $*$-homomorphism $ \psi ^{- 1} \circ 
\varphi \colon M_r \to E / (E \cap J_D)$ for $r \geq 2$. The trace-kernel 
ideal $J_{T(D)^\theta}$ is defined by taking the supremum over invariant 
traces, Definition 2.5 of \cite{ggnv}. Since $\mathrm{T} (D)^\theta = \mathrm{T} 
(D)$, this is the same supremum used to define $J_D$. Thus $J_{T(D)^\theta}=J_D$, 
and the matrix maps into $E/(E\cap J_D)$ imply precisely the McDuff property
with respect to invariant traces in Definition 4.1 of \cite{ggnv}.

Set $B = D \rtimes_\theta \mathbb{Z}$. Aperiodicity implies pointwise 
outerness, so $B$ is simple by Theorem 3.1 of \cite{KishSimple}. 

Let $H \subseteq B$ be a finite set, $\varepsilon>0$, $r \geq 2$, and let
$b \in B_+ \setminus \{0\}$. Lemma 5.1 of \cite{ho} provides a nonzero 
$c \in D_+$ with $c \precsim_B b$. Set $a = c / \|c\|$, so $a \precsim_B b$. 
Every trace of $D$ is faithful and $T(D)$ is compact. Therefore, 
$\delta = \min_{\rho \in T (D)} \rho (a) >0$.

Let $u \in B = D \rtimes_\theta \mathbb{Z}$ be the implementing unitary, so that
$u^k d u^{-k} = \theta^k(d)$ for $d \in D$ and $k \in \mathbb{Z}$.
For each $h\in H$, choose a finite set $K_h \subseteq \mathbb{Z}$
and elements $d_{h, k}\in D$ such that
\begin{equation} \label{eq:approxyhh}
y_h = \sum_{k \in K_h} d_{h,k} u^k \quad \mbox{and} \quad
 \|h - y_h\| <\frac{\varepsilon}{4}.
\end{equation}
Now, set 
$F = \{d_{h, k}\colon h \in H, k \in K_h\} \subseteq D$, 
$K = \bigcup_{h \in H} K_h \subseteq \mathbb{Z}$, 
$C=\max_{h \in H}\sum_{k \in K_h}(1 + \|d_{h, k}\|)$, and 
$0 < \eta < \min \left\{\delta, \frac{\varepsilon}{2 (1 + C)}\right\}$.

By applying Proposition 4.2 of \cite{ggnv}, we obtain a cpc order 
zero map $\rho_0 \colon M_r \to D$ such that
\begin{enumerate}
\item
$\|\rho_0 (x) d_{h,k} - d_{h,k} \rho_0 (x)\| < \eta$ for all $h \in H$, $k \in K_h$, and 
$x \in M_r$ with $\|x\| = 1$.
\item
$\| \theta^k (\rho_0 (x)) - \rho_0 (x)\| < \eta$ for all $x \in M_r$ 
with $\|x\| \leq 1$ and $k \in K$.
\item \label{comparisonrhoeta}
$d_\rho (1 - \rho_0 (1)) < \eta$  for $\rho \in \mathrm{T} (D)$.
\end{enumerate}

Let $\iota\colon D \to B$ be the canonical unital inclusion. Now, define
$ \rho = \iota \circ \rho_0 \colon M_r \to B$ by $x \mapsto \iota (\rho_0 (x))$.

Fix $h \in H$, $x \in M_r$ with $\|x\| \leq 1$, and set $w = \rho_0 (x)$,
so $\rho (x) = \iota (w)$ and $\|w\| \leq 1$. By covariance, we have
$u^k \iota (w) = \iota (\theta^k (w)) u^k$. Hence, for each $k \in K_h$, we have
\[
\begin{split}
{}\rho(x) d_{h, k} u^k - d_{h, k} u^k \rho(x) 
& = \iota \left(wd_{h, k} - d_{h, k} \theta^k (w)\right) u^k\\
& = \iota \left((w d_{h,k} - d_{h,k} w) + d_{h, k}(w - \theta^k(w))\right) u^k ,
\end{split}
\]
which yields
\[
\|\rho (x) d_{h, k} u^k - d_{h, k} u^k \rho (x) \|
\leq \| w d_{h, k} - d_{h, k}  w\| + \|d_{h, k}\| \|w - \theta^k (w)\|
\leq \eta (1 + \|d_{h,k}\|).
\]
Now, by using \eqref{eq:approxyhh} and choice of $\eta$,
we have 
\[
\begin{split}
\|\rho (x) y_h - y_h \rho (x)\|
& \leq \sum_{k \in K_h} \|\rho(x) d_{h,k} u^k - d_{h,k} u^k \rho(x)\| \\
& \leq \eta \sum_{k \in K_h}(1 + \|d_{h,k}\|) \leq \eta C \leq (1 + C) \eta 
< \frac{\varepsilon}{2}.
\end{split}
\]
By using $\|\rho (x)\| \leq 1$ and \eqref{eq:approxyhh}, we obtain
\[
\begin{split}
\|\rho (x) h - h \rho (x)\|
& \leq \|\rho (x) y_h - y_h \rho (x)\| + 2\|\rho(x)\| \|h - y_h\|\\
& < \frac{\varepsilon}{2} + \frac{\varepsilon}{2} = \varepsilon.
\end{split}
\]

By using \eqref{comparisonrhoeta}, for every $\tau \in \mathrm{T} (D)$, we have
\[
d_\tau (1_D - \rho_0 (1)) < \eta < \delta \leq \tau (a) \leq d_\tau (a).
\]
Strict comparison in $D$ implies $1_D - \rho_0 (1) \precsim_D a$.
Finally, we have 
\[
1_B - \rho (1) = \iota (1_D - \rho_0 (1)) \precsim_B \iota (a) \precsim_B b.
\]
Thus $B$ is tracially $\mathcal{Z}$-stable by Definition \ref{def:tZA}. 
Therefore, Theorem 3.3 of \cite{ho} implies strict comparison in $B$.
\end{proof}

The above theorem guarantees that the resulting crossed product is 
nonnuclear tracially $\mathcal{Z}$-stable. However, if we assume that 
$D$ is nuclear, the crossed product will be $\mathcal{Z}$-stable.
We ask the following question.

\begin{qst}
Suppose $D$ and $\theta$ are the same as in Theorem \ref{nonnuc}. Is there 
any example that the resulting crossed product fails to be $\mathcal{Z}$-stable?
\end{qst}

If the above question has an affirmative answer, then we also have the following.
Set $A = D \rtimes_\theta \mathbb{Z}$ with $\alpha = \widehat{\theta}$.
Simplicity of $D$ and pointwise outerness imply simplicity of $A$
by Theorem 3.1 of \cite{KishSimple}. Approximate representability 
implies the Rokhlin property of the dual action by Proposition 2.8 
\cite{gkk}. We know that $ A^\alpha = D$ and Takai duality implies
$ A \rtimes_\alpha \mathbb{T} \cong
 D \otimes K \bigl(\ell^2(\mathbb{Z})\bigr)$.
The latter algebra is $\mathcal{Z}$-stable by local cyclic implementation
and the proof of Theorem \ref{prop:compact}.

\section*{Acknowledgements}
This project started from 2022, when the author was a PhD student at 
Tarbiat Modares University, where some parts were done there.
Most of the work was done when he was a postdoctoral researcher at East 
China Normal University, Research Center for Operator Algebras from 2024 
to April 2026. The author gratefully acknowledges support from that university. 
We would like to gratefully thank the College of Mathematics and Statistics, 
Center of Mathematics, Chongqing University, in which the author is doing his postdoc.

\section*{AI Declaration}
All of the main ideas of this paper, including the research questions, which are
essentially inspired by \cite{hirsh}, the main strategy of proofs and the proofs 
themselves have been developed by the author during the past four years.
Theorem \ref{nonnuc} used Theorem 5.9 of \cite{g2026} and ChatGPT-6 Pro
was used for some parts of the proof, mostly to fix minor gaps in our initial proof. 

ChatGPT-6 Pro was also used to assist with checking all mathematical arguments, 
editorial refinement, proofreading, doing minor corrections, and LaTeX codes. 
The author has checked and substantially revised all mathematical arguments 
generated by AI and takes full responsibility for the final version.

\raggedbottom

\end{document}